\documentclass[12pt,reqno]{amsart}
\usepackage{amsmath,amssymb,latexsym, amsthm, amscd, mathrsfs, stmaryrd} 
\usepackage[linktocpage=true]{hyperref}
\hypersetup{colorlinks,linkcolor=blue,urlcolor=cyan,citecolor=blue}
\usepackage{tikz-cd}
\usepackage{tikz}
\usetikzlibrary{arrows.meta}
\usetikzlibrary{decorations.pathreplacing}

\usepackage[all]{xy}
\usepackage{hyperref}
\usepackage{color}
\usepackage{enumitem}
\newcommand{\nc}{\newcommand}
\nc{\browntext}[1]{\textcolor{brown}{#1}}
\nc{\greentext}[1]{\textcolor{green}{#1}}
\nc{\redtext}[1]{\textcolor{red}{#1}}
\nc{\bluetext}[1]{\textcolor{blue}{#1}}
\nc{\brown}[1]{\browntext{ #1}}
\nc{\green}[1]{\greentext{ #1}}
\nc{\red}[1]{\redtext{ #1}}
\nc{\blue}[1]{\bluetext{ #1}}
\nc{\zb}[1]{\redtext{From zb: #1}}

\newtheorem{theorem}{Theorem}  [section]
\newtheorem{corollary}[theorem]{Corollary}
\newtheorem{lemma}[theorem]{Lemma}

\newtheorem{proposition}[theorem]{Proposition}

\newtheorem{definition}[theorem]{Definition}

\theoremstyle{remark}
\newtheorem{remark}[theorem]{Remark}

\numberwithin{equation}{section}

\def \bL{\mathbb{Z}^2}

\newcommand{\cc}{{\mathcal C}}

\def \co{\mathcal O}

\def \ch{{\mathcal H}}

\def \ct{\widetilde{{{\mathcal T}}}}
\def \bS{\mathbf S}

\def \tMH{{\cs\cd\widetilde{\ch}}}

\renewcommand{\mod}{\operatorname{mod}\nolimits}

\numberwithin{equation}{section}

\newtheorem{innercustomthm}{{\bf Theorem}}
\newenvironment{customthm}[1]
{\renewcommand\theinnercustomthm{#1}\innercustomthm}
{\endinnercustomthm}

\renewcommand{\ker}{\operatorname{Ker}\nolimits}

\newcommand{\Hom}{\operatorname{Hom}\nolimits}

\newcommand{\Ext}{\operatorname{Ext}\nolimits}
\newcommand{\Fac}{\operatorname{Fac}\nolimits}
\newcommand{\add}{\operatorname{add}\nolimits}

\newcommand{\mrm}{\mathrm}

\newcommand{\End}{\mrm{End}}

\newcommand{\N}{\mathbb N}

\newcommand{\Q}{\mathbb Q}

\newcommand{\F}{\mathbb F}

\newcommand{\arxiv}[1]{\href{http://arxiv.org/abs/#1}{\tt arXiv:\nolinkurl{#1}}}

\newcommand{\Z}{\mathbb Z}

\def \cu{\mathcal U}

\newcommand{\sqq}{{\bf v}}

\def \cc{\mathcal C}
\def\ca{\mathcal A}
\newcommand{\Iso}{\operatorname{Iso}\nolimits}
\renewcommand{\Im}{\operatorname{Im}\nolimits}

\newcommand{\coh}{\operatorname{coh}\nolimits}

\newcommand{\rep}{\operatorname{rep}\nolimits}
\newcommand{\Ker}{\operatorname{ker}\nolimits}

\def \cohP{\coh\mathbb{P}^1_{\mathrm{gr}}} 
\def \repAdinf{\rep_\bfk \stackrel{\longleftrightarrow}{A_{\infty}^{\infty}}}
\def \repAsinf{\rep_\bfk \stackrel{\longleftrightarrow}{A_{\infty}}}
\def \repAdinfany{\rep_\bfk \stackrel{\longrightarrow}{A_{\infty}^{\infty}}}
\def \repAsinfany{\rep_\bfk \stackrel{\longrightarrow}{A_{\infty}}}
\def \modZokx{\operatorname{mod}_0^{\mathbb{Z}}\bfk[X]}

\def \cs{{\mathcal{S}}}
\def \ch{\mathcal H}
\def \cd{\mathcal D}
\def\bfk{\mathbf{k}}

\def \ce{\mathcal E}
\def \cb{\mathcal B}

\def \vx{\vec{x}}
\def \vy{\vec{y}}

\def \bX{{\mathbb{X} }} 
\def \c0X{{\coh_0(\bX)}}

\allowdisplaybreaks

\usepackage{tikz}
\usepackage{tabularx}
\usepackage{chngcntr} 
\counterwithin{figure}{section}
\counterwithin{table}{section}
\usetikzlibrary{
cd,
shapes,
arrows,
positioning,
decorations.markings,
decorations.pathmorphing,
circuits.logic.US,
circuits.logic.IEC,
fit,
calc,
plotmarks,
matrix
}

\begin{document}
\nocite{*}

\title[Hall algebra approach to the quantum group $\mathcal{U}_{\mathbf{v}}(\mathfrak{sl}_{\infty})$]
{Hall algebra approach to 
	the quantum group $\mathcal{U}_\sqq(\mathfrak{sl}_{\infty})$}

\author[Hui Chen]{Hui Chen}
\address{School of Biomedical Engineering and Informatics, Nanjing Medical University, Nanjing 211166, P. R. China}
\email{huichen@njmu.edu.cn}

\author[Zhongwei Fang]{Zhongwei Fang}
\address{School of Mathematical Sciences,
	Xiamen University, Xiamen 361005, P.R.China}
\email{fangzw1999@stu.xmu.edu.cn}

\author[Shiquan Ruan]{Shiquan Ruan}
\address{ School of Mathematical Sciences,
	Xiamen University, Xiamen 361005, P.R.China}
\email{sqruan@xmu.edu.cn}


\begin{abstract}
	In this paper, we investigate the semi-derived Ringel--Hall algebras of several hereditary abelian categories, and show that each of them is isomorphic to the quantum group $\mathcal{U}_\sqq(\mathfrak{sl}_\infty)$.  Moreover, we provide a categorical realization of the isomorphism between $\mathcal{U}_\sqq(\mathfrak{sl}_\infty)$ and $\mathcal{U}_\sqq(\mathfrak{sl}_{+\infty})$.
\end{abstract}

\maketitle
\setcounter{tocdepth}{1}
\tableofcontents

\section{Introduction}

\subsection{Background}

The Ringel--Hall algebra approach to quantum groups, which has been developed since the 1990s, shows a deep relation between Lie theory and algebraic representation theory. Let $Q$ be a quiver whose underlying graph is the Dynkin diagram of a Kac--Moody algebra $\mathfrak{g}$ and let $\mod (\bfk Q)$ be the category of finite-dimensional representations of $Q$ over a finite field $\bfk=\mathbb{F}_{q}$. According to Ringel and Green (\cite{ringel1990hall}, \cite{green1995hall}), the composition subalgebra of the Hall algebra $\ch(\mod (\bfk Q))$ is isomorphic to the positive part of the quantum group $\cu_{\sqq}(\mathfrak{g})$, where $\sqq$ specializes to $\sqrt{q}$.

Since then there have been many attempts to construct Ringel--Hall algebras from suitable categories in order to realize the whole quantum groups. One such approach is the Drinfeld double of the twisted extended Ringel--Hall algebra $\widetilde{\ch}^e(\ca)$ from hereditary abelian category $\ca$ to realize the whole quantum group (\cite{xiao1997drinfeld}, \cite{sevenhant1999double}). In \cite{lu2021semi}, the semi-derived Ringel--Hall algebra, denoted by $\cs\cd\ch(\ca)$, is defined as the localization of a quotient of the Ringel--Hall algebra of the category of $\mathbb{Z}/2$-graded complexes over $\ca$, and its twisted version is isomorphic to the Drinfeld double Hall algebra $\cd\widetilde{\ch}(\ca)$. 

Now from another perspective, a generalized Cartan matrix of infinite order is called an infinite affine matrix if every finite principal minor is positive. The infinite rank affine Lie algebras are extensions of the classical finite-dimensional simple Lie algebras to infinite-dimensional cases \cite{kac1990infinite}, and there is a complete list of such algebras, which can be defined via the infinite rank matrices:
\[A_{\infty}^{\infty},\,A_{\infty},\,B_{\infty},\,C_{\infty},\,D_{\infty}.\]

 In this paper, we consider infinite rank matrices of type \(A\) and the associated Lie algebras. The one‑sided version \(A_\infty\), indexed by \(\mathbb N^+\), is the tridiagonal matrix with diagonal entries \(2\), adjacent off‑diagonal entries \(-1\), and zeros elsewhere. Its two‑sided analogue \(A_{\infty}^{\infty}\), indexed by \(\mathbb Z\), has exactly the same pattern. We use the same symbols \(A_\infty\) and \(A_{\infty}^{\infty}\) to denote the underlying graphs of the respective matrices, namely the quivers with vertex sets \(\mathbb N^+\) and \(\mathbb Z\), respectively, and edges between consecutive vertices. Hence, whenever we speak of the quiver of type \(A_\infty\) or \(A_{\infty}^{\infty}\), we refer to the graph, not the matrix. By \cite{Levendorsky:1991eh,mansuy2015extremal}, there is a construction of the quantized universal enveloping algebra $\cu_{\sqq}(\mathfrak{sl}_{\infty})$, in the sense of the quantum group theory of Drinfeld \cite{drinfeld1986quantum}. 
 
We say that $Q$ has no infinite directed path if there does not exist
pairwise distinct vertices $x_0,x_1,x_2,\ldots$ such that
\[
x_i\longrightarrow x_{i+1}
\]
is an arrow in $Q$ for every $i\geq 0$, and there does not exist
pairwise distinct vertices $\ldots,x_2,x_1,x_0$ such that
\[
x_{i+1}\longrightarrow x_i
\]
is an arrow in $Q$ for every $i\geq 0$. Let $Q$ be a connected quiver with infinitely many vertices and no infinite directed path, and assume that $Q$ is \textit{locally finite}, i.e., every vertex is adjacent to only finitely many other vertices. Let \(Q^{\mathrm{op}}\) be the quiver obtained from \(Q\) by reversing all arrows. Let \(\rep_\bfk Q\) denote the finite-dimensional representation category of the quiver \(Q\) over a field $\bfk$. From \cite{reiten2001noetherianhereditarycategoriessatisfying}, there exists a noetherian hereditary abelian category \(\mathcal{C}\) which is derived equivalent to \(\operatorname{rep}_\bfk Q\) and which has no nonzero projective or injective objects. A natural question then is: how are the Ringel–Hall algebras of \(\operatorname{rep} Q\) and \(\mathcal{C}\) related to the quantized universal enveloping algebra of infinite‑rank affine Lie algebra associated with \(Q\) .

The aim of this paper is to develop a Ringel--Hall algebra approach to the quantum enveloping algebra $\cu_{\sqq}(\mathfrak{sl}_{\infty})$ (the specific definition given in Def.\ref{Uqrelation}) using the representation theory of $A_{\infty}^{\infty}$ quiver together with the category of coherent sheaves over the projective line in its graded version.

\subsection{Main results}
 To be able to state our results, we first give some basic notations. 

\begin{itemize}
	\item [(a)] $\modZokx$: the category of finite-dimensional $\mathbb{Z}$-graded  modules over the coordinate ring $\bfk[X]$ (which is isomorphic to the path algebra of the Jordan quiver) with $\deg X=1$.
	
	\item [(b)] $\cohP$: the category of coherent sheaves over the \textit{graded} projective line (see \cite{smith1998curves}), defined as the Serre quotient category $\mod^{\mathbb{Z}^2}(\bfk[X_{1},X_{2}])/$(finite length), where $\deg X_1=(1,0)$ and $\deg X_2=(0,1)$. In fact, it is the $\mathbb{Z}A_{\infty}^{\infty}$-type category mentioned in \cite{reiten2001noetherianhereditarycategoriessatisfying}.
	
	\item [(c)] $\repAdinf$ (\textit{respectively}, $\repAsinf$) : the finite-dimensional representation category of the quiver $\stackrel{\longleftrightarrow}{A_{\infty}^{\infty}}$ (\textit{respectively},  $\stackrel{\longleftrightarrow}{A_{\infty}}$), where $\stackrel{\longleftrightarrow}{A_{\infty}^{\infty}}$ (\textit{respectively}, $   \stackrel{\longleftrightarrow}{A_{\infty}}$) is the quiver of type $A_{\infty}^{\infty}$ (\textit{respectively}, $A_{\infty}$) with zigzag orientation. 
	
	\item [(d)] $\repAdinfany$ (\textit{respectively},  $\repAsinfany$) : the finite-dimensional representation category of the quiver $\stackrel{\longrightarrow}{A_{\infty}^{\infty}}$ (\textit{respectively},   $\stackrel{\longrightarrow}{A_{\infty}}$), where $\stackrel{\longrightarrow}{A_{\infty}^{\infty}}$ (\textit{respectively}, $   \stackrel{\longrightarrow}{A_{\infty}}$) is any quiver of type $A_{\infty}^{\infty}$ (\textit{respectively, }$A_{\infty}$) with arbitrary orientation without infinite directed paths.  
	
	\item [(e)] $\cu_{\sqq}(\mathfrak{sl}_{\infty})$: the quantization of the Lie algebra \(\mathfrak{sl}_{\infty}\) over \(\mathbb{Q}(\sqq)\), where $\mathfrak{sl}_{\infty}:=\{a\in\mathfrak{gl}_{\infty}\big|\operatorname{tr} a=0\big.\}.$ Here $\mathfrak{gl}_{\infty}$ is the Lie algebra of all complex matrices $(a_{ij})_{i,j\in\Z}$, such that the number of non-zero $a_{ij}$ is finite, with the usual bracket, see \cite{kac1990infinite}. 
	
	\item [(f)] $\cu_{\sqq}(\mathfrak{sl}_{+\infty})$: the quantization of the Lie algebra \(\mathfrak{sl}_{+\infty}\) over \(\mathbb{Q}(\sqq)\), where $\mathfrak{sl}_{+\infty}:=\{a\in\mathfrak{gl}_{+\infty}\big|\operatorname{tr} a=0\big.\}.$ The only distinction in the definitions of $\mathfrak{gl}_{+\infty}$ and $\mathfrak{gl}_{\infty}$ lies in replacing the index set $\Z$ with $\N^+$.
	
	\item [(g)] $\cs\cd\widetilde{\ch}_{red}(\ca)$: the reduced twisted semi-derived Ringel--Hall algebra of a hereditary abelian category $\ca$, see \cite{lu2021semi}.
\end{itemize}

Now we can state our main results.

\begin{customthm}{\bf A}\label{thmA}
	The following are isomorphic as $\mathbb{Q}(\sqq)$ algebras:
	\begin{itemize}
		\item [(1)] $\cu_{\sqq}(\mathfrak{sl}_{\infty})$;
		\item [(2)] $\cu_{\sqq}(\mathfrak{sl}_{+\infty})$;
		\item [(3)] $\cs\cd\widetilde{\ch}_{red}(\modZokx)$ ;
		\item [(4)] $\cs\cd\widetilde{\ch}_{red}(\coh\mathbb{P}^1_{\text{gr}})$;
		\item [(5)] $\cs\cd\widetilde{\ch}_{red}(\repAdinf)$;
		\item [(6)] $\cs\cd\widetilde{\ch}_{red}(\repAsinf)$; 
		\item [(7)] $\cs\cd\widetilde{\ch}_{red}(\repAdinfany)$;
		\item [(8)] $\cs\cd\widetilde{\ch}_{red}(\repAsinfany)$.
	\end{itemize}
\end{customthm}

The strategy of the proof of Theorem \ref{thmA} is as follows. First, we establish some derived equivalences among the relevant abelian categories:

\begin{customthm}{\bf B}\label{thmB}
	There are derived  equivalences:
	\[\modZokx \stackrel{der.}{\simeq} \repAsinf\stackrel{der.}{\simeq} \repAsinfany,\] 
	and similarly, there are derived equivalences:
	\[\coh\mathbb{P}^1_{\text{gr}}  \stackrel{der.}{\simeq} \repAdinf \stackrel{der.}{\simeq} \repAdinfany.\] 
\end{customthm}

The derived equivalences in Theorem \ref{thmB} are induced by two-sided hom-support finite tilting classes. Hence Lem.\ref{leminvariant} yields isomorphisms among $(3),\, (6)$ and $(8)$, as well as among $(4),\, (5)$ and $(7)$.

Next, we establish concrete isomorphisms between  $(1)$ and $(3)$. For the specific definitions of these notations, refer to Def.\ref{Uqrelation} and Sect.\ref{sectionSHD}.

\begin{customthm}{\bf C}\label{thmC}
		The following assignments for $i\in\mathbb{Z}$:
	\[\begin{aligned}
		E_{i} \mapsto \frac{-1}{q-1}[C_{S_{i}}]&,\qquad F_{i} \mapsto \frac{\sqq}{q-1}[C_{S_{i}}^*],\\
		K_{i} \mapsto [K_{S_{i}}]&, \qquad K_{i}^{-1} \mapsto [K_{S_{i}}^*],
	\end{aligned}\]
	define an isomorphism 
	\[\Phi_{1}:\quad \cu_{\sqq}(\mathfrak{sl}_{\infty}) \stackrel{\cong}{\longrightarrow}\cs\cd\widetilde{\ch}_{red}(\modZokx).\]
	 Here, $S_{i}$ is the simple module in $\modZokx$ given by $\bfk[X]/(X)(i)$. 
\end{customthm}

Thirdly, we establish concrete isomorphisms between  $(2)$ and $(6)$, as well as $(1)$ and $(5)$.

\begin{customthm}{\bf D}\label{thmD}
	The following assignments for $i\in\mathbb \N^+$:
	\[\begin{aligned}
		E_{i} \mapsto \frac{-1}{q-1}[C_{A_{i,i}}]&,\qquad F_{i} \mapsto \frac{\sqq}{q-1}[C_{A_{i,i}}^*],\\
		K_{i} \mapsto [K_{A_{i,i}}]&, \qquad K_{i}^{-1} \mapsto [K_{A_{i,i}}^*],
	\end{aligned}\]
	define an isomorphism 
	\[\Phi_{2}:\quad\cu_{\sqq}(\mathfrak{sl}_{+\infty}) \stackrel{\cong}{\longrightarrow}\cs\cd\widetilde{\ch}_{red}(\repAsinf).\] Here, $A_{i,i}$ is the simple representation of $\overset{\longleftrightarrow}{A_{\infty}}$ supported at vertex $i$, i.e. the vector spaces $V_i=\bfk$ and $V_j=0$ for $j\neq i$, for $i,\,j\in \N^+$. 
	Moreover, by simply changing the index set from 
	$\mathbb{N}^{+}$ to $\mathbb{Z}$, an algebra isomorphism 
\[\Phi_{3}:\quad\cu_{\sqq}(\mathfrak{sl}_{\infty}) \stackrel{\cong}{\longrightarrow}\cs\cd\widetilde{\ch}_{red}(\repAdinf),\] can be obtained.
\end{customthm}


Theorem \ref{thmB} and Theorem \ref{thmD} give the isomorphisms among $(2), (3), (6)$ and $(8)$, as well as $(1), (4), (5)$ and $(7)$. By Theorem \ref{thmC}, we obtain Theorem \ref{thmA}.

\subsection{Organization}
The paper is organized as follows. In Section~\ref{sect_2}, we recall some preliminary definitions and properties. Section~\ref{sect_3} introduces two hereditary categories of type \(A_{\infty}\) and proves that they are derived equivalent. In Section~\ref{sect_4}, we introduce certain hereditary categories of type \(A_{\infty}^{\infty}\) and, at the end of the section, show that they are also derived equivalent. Together, Sections~\ref{sect_3} and~\ref{sect_4} establish Theorem \ref{thmB}. Finally, in Section~\ref{sect_5}, we provide the proofs of Theorems \ref{thmC} and \ref{thmD}.

\section{Preliminaries}\label{sect_2}
In this section, we recall some basic definitions and results on tilting theory, Lie algebras, quantum groups, Ringel--Hall algebras and semi-derived Ringel--Hall algebras.

\subsection{Torsion pair and tilting class}
Let $\mathcal{A}$ be a hereditary Ext-finite abelian category over a field $\bfk$. A \textit{split torsion pair} $(\mathcal{T},\mathcal{F})$ in $\mathcal{A}$ is a pair of additive subcategories such that 
\[
\operatorname{Hom}_{\mathcal{A}}(\mathcal{T},\mathcal{F})=0=\operatorname{Ext}_{\mathcal{A}}^1(\mathcal{F},\mathcal{T}),
\]
and for every object $A\in\mathcal{A}$, there exist $T\in\mathcal{T}$ and $F\in\mathcal{F}$ with $A\cong T\oplus F$.

Using the theory of $t$-structures, one obtains inside the bounded derived category $D^b(\mathcal{A})$ a hereditary abelian subcategory $\mathcal{A}'$ which admits a split torsion pair $(\mathcal{F}[1],\mathcal{T})$. This construction of $\mathcal{A}'$ from $\ca$ is called tilting with respect to the torsion pair $(\mathcal{T},\mathcal{F})$; see \cite{Faisceaux, HRS}.

 Let $Q$ be a connected locally finite quiver with infinitely many vertices and no infinite directed paths, as in the introduction. From \cite{reiten2001noetherianhereditarycategoriessatisfying}, we know that $\mathcal{B}:=\rep_\bfk Q$ is a hereditary abelian Ext-finite category. Let \( \mathcal{T} \) denote the additive full subcategory spanned by objects in the preinjective component of \( \mathcal{B} \), and let \( \mathcal{F} \) be the additive full subcategory whose indecomposable objects lie outside the preinjective component.
Let \( \mathcal{C} \) be the hereditary abelian category (taken from the bounded derived category \( D^b(\mathcal{B}) \)) constructed from $\mathcal{B}$ by tilting with respect to \( (\mathcal{T}, \mathcal{F}) \) and shifting the result one position right, namely, we may write \( \mathcal{C} = \mathcal{T}[-1] \oplus \mathcal{F} \). 

The category \( \mathcal{C} \) contains a component \( \Sigma \) of type \( \mathbb{Z}Q^{\mathrm{op}} \), formed by merging the preprojective and preinjective components of \( \mathcal{B} \). Consider a section 
\( Q' \subseteq \mathbb{Z}Q \), let \( \mathcal{F}_1 \) be the additive category spanned by indecomposable objects of the form \( \tau^i C \) (where \( C \in Q' \) and \( i > 0 \)), and let \( \mathcal{T}_1 \) be the additive category spanned by all other indecomposable objects in \( \mathcal{C} \). Let \( \mathcal{D} \) be the hereditary abelian category obtained by tilting \( \mathcal{C} \) with respect to \( (\mathcal{T}_1, \mathcal{F}_1) \).  

\begin{figure}[htbp]\label{fig1}
\centering
\begin{tikzpicture}
    \node at (7.1,0.4)   {$\cb$};
    \node at (2,0.4)   {$\cb[-1]$};
    \node at (7.5,-1)   {$\mathcal{T}$};
    \node at (5.5,-1)   {$\mathcal{F}$};
    \draw[thick] (0,0) -- (4,0) -- (3,-2) -- (-1,-2) -- (0,0);
    \draw[thick] (2.1,0) -- (1.5,-0.8) -- (1.7,-1.2) -- (1.1,-2); 
    \draw[thick] (5.1,0) -- (9.1,0) -- (8.1,-2) -- (4.1,-2) -- (5.1,0); 
    \draw[thick] (7.1,0) -- (6.5,-0.8) -- (6.7,-1.2) -- (6.1,-2); 
    \draw[decorate, decoration={brace, amplitude=10pt,mirror}] (1.1,-2) -- (6.1,-2)
    node[midway, below=14pt] {$\mathcal{C}$};
    \draw[thick,red] (3,0) -- (2.5,-0.7) -- (2.6,-1.3)
    node[midway, right] {$Q'$} -- (2,-2); 
    \draw[thick,red] (8.1,0) -- (7.6,-0.7) -- (7.7,-1.3) -- (7.1,-2); 
    \draw[decorate, decoration={brace, amplitude=20pt,mirror}] (2,-2) -- (7.1,-2) 
    node[midway, below=24pt] {$\mathcal{D}$};
\end{tikzpicture}
\caption{The diagram of $\cb,\,\cc,\,\cd$.}
\end{figure}

The following lemma  is taken from {\cite[Lem. II.3.4]{reiten2001noetherianhereditarycategoriessatisfying}}, which demonstrates the derived equivalence between categories with respect to split torsion pairs. 

\begin{lemma}[{\cite{reiten2001noetherianhereditarycategoriessatisfying}}]\label{lemderivedeq}
	Keep the notation as above, then \( (\mathcal{T}, \mathcal{F})\)  is a split torsion pair in \( \mathcal{B} \) and \( (\mathcal{T}_1, \mathcal{F}_1) \) is a split torsion pair in \( \mathcal{C} \). Moreover, $\cb,\,\cc$ and $\cd$ are derived equivalent, where $\cc$ has no non-trivial projective or injective objects and the projective objects in \( \mathcal{D} \) are given by \( Q'\).
\end{lemma}

A $\mathbf{k}$-category $\ce$ is called \textit{locally bounded} if all morphism spaces of $\ce$ are finite dimensional over $\mathbf{k} $, and for a fixed object $A$ there are only finitely many non-isomorphic objects $X$, such that $\Hom_{\ce}(A,X)\neq 0$ or $\Hom_{\ce}(X,A)\neq 0$. 

\begin{definition}[{\cite{lenzing2006hereditaryEuler}}]\label{tilting class}
	A \textit{tilting class} $\Theta$ in $\mathcal{A}$ is a full subcategory consisting of indecomposable objects satisfying the three conditions:
	
	\begin{itemize}
		\item[(a)] $\operatorname{Ext}^1_\ca(T_1, T_2) = 0$ for any $T_1, T_2\in \Theta$;
		
		\item[(b)] Any $X$ from $\mathcal{A}$ with $\operatorname{Hom}_\ca(T, X) = 0 = \operatorname{Ext}_\ca^1(T, X)$ for all $T \in \Theta$ is the zero object;
		
		
		\item [(c)]$\Theta$ is locally bounded.
	\end{itemize}
\end{definition}
For an object $A\in\mathcal{A}$, we denote by $\add A$ the full subcategory of $\mathcal{A}$ whose objects are the finite direct sums of finite direct summands of $A$; and denote by $\Fac\,A$ the full subcategory of $\mathcal{A}$ formed by the epimorphic images of objects in $\add\,A$. It is known that for a tilting class $\Theta$,
$\add\Theta$ is a Krull--Schmidt additive category with finite-dimensional morphism spaces, since $\ca$ is $\Ext$-finite and hereditary. Recall from \cite[Prop.6.3]{lenzing2006hereditaryEuler} that there is a torsion pair $(\mathcal{T},\mathcal{F})$ in $\ca$ induced by $\Theta$, where $$\mathcal{T}=\Fac\Theta=\Ker \Ext^1_\ca(\Theta,-)\text{ and } \mathcal{F}=\{ C\in \operatorname{obj}\ca \mid \operatorname{Hom}_\ca(\Theta, C) = 0\}.$$ 


Following the notion of a \emph{hom-support finite} class introduced in
\cite[Section~2]{JaworskaPastuszak}, we use the two-sided version.

\begin{definition}[{\cite{JaworskaPastuszak}}]
A tilting class $\Theta$ in $\mathcal A$ is called
\emph{two-sided hom-support finite} if, for any
$A\in\mathcal A$, both sets
\[
\left\{
T\in\Theta/{\cong}
\ \middle|\
\operatorname{Hom}_{\mathcal A}(T,A)\neq 0
\right\}
\quad\text{and}\quad
\left\{
T\in\Theta/{\cong}
\ \middle|\
\operatorname{Hom}_{\mathcal A}(A,T)\neq 0
\right\}
\]
are finite.
\end{definition}

Let $\mathcal X$ be a full additive subcategory of $\mathcal A$.
A morphism $f:X_A\to A$ with $X_A\in\mathcal X$ is called
a \textit{right $\mathcal X$-approximation} if every morphism $X\to A$
with $X\in\mathcal X$ factors through $f$. The subcategory $\mathcal X$ is \textit{contravariantly finite} if and only if any object of $\ca$ has a right $\mathcal X$-approximation.
Left approximations and covariant finiteness are defined dually.
The subcategory $\mathcal X$ is \textit{functorially finite} if it is
both contravariantly and covariantly finite.

\begin{lemma}\label{lem:hom-support}
If $\Theta$ is two-sided hom-support finite, then
$\add\Theta$ is functorially finite in $\mathcal A$.
\end{lemma}

\begin{proof}
By \cite[Lem.~2.5]{JaworskaPastuszak},
$\add\Theta$ is contravariantly finite.
Fix $A\in\mathcal A$, choose representatives
$T_1,\ldots,T_r$ of the classes in $\Theta$ with
$\operatorname{Hom}_{\mathcal A}(A,T_i)\ne0$, and a basis
$\{g_{i,s}\}_{s=1}^{d_i}$ of each such Hom-space.
Define
\[
g_A:A\longrightarrow\bigoplus_{i=1}^r T_i^{\oplus d_i}
\]
by taking the $g_{i,s}$ as its components.
Every morphism from $A$ to an object of $\Theta$
factors through $g_A$ by the choice of these bases.
The same holds for finite direct sums and direct summands,
so $g_A$ is a left $\add\Theta$-approximation.
Thus $\add\Theta$ is functorially finite.
\end{proof}

Recall that
$\mathcal T=\operatorname{Fac}\Theta
=\ker\operatorname{Ext}^1(\Theta,-)$.

\begin{lemma}\label{lemTilting}
Assume that $\add\Theta$ is contravariantly finite.
If $Z\in\mathcal T$ satisfies $\operatorname{Ext}^1(Z,X)=0$
for all $X\in\mathcal T$, then $Z\in\add\Theta$.
\end{lemma}

\begin{proof}
Since $\add\Theta$ is contravariantly finite, choose a
right $\add\Theta$-approximation $\pi:T^0\to Z$.
As $Z\in\mathcal T=\operatorname{Fac}\Theta$, there exists
an epimorphism $p:T^1\to Z$ with $T^1\in\add\Theta$.
The approximation property gives a morphism
$h:T^1\to T^0$ such that $p=\pi h$.
Since $p$ is an epimorphism, so is $\pi$.
Thus, setting $K:=\ker\pi$, we obtain
\[
0\longrightarrow K\longrightarrow T^0
\xrightarrow{\pi}Z\longrightarrow0.
\]

For every $U\in\Theta$, applying
$\operatorname{Hom}_{\mathcal A}(U,-)$ gives the exact
sequence
\[
\begin{aligned}
\operatorname{Hom}_{\mathcal A}(U,T^0)
&\xrightarrow{\operatorname{Hom}_{\mathcal A}(U,\pi)}
\operatorname{Hom}_{\mathcal A}(U,Z)\\
&\longrightarrow
\operatorname{Ext}_{\mathcal A}^1(U,K)
\longrightarrow
\operatorname{Ext}_{\mathcal A}^1(U,T^0).
\end{aligned}
\]
The first map is surjective because $\pi$ is a right
$\add\Theta$-approximation. Moreover,
$\operatorname{Ext}_{\mathcal A}^1(U,T^0)=0$ since
$T^0\in\add\Theta$ and $\Theta$ is a tilting class.
Exactness therefore implies
$\operatorname{Ext}_{\mathcal A}^1(U,K)=0$ for every
$U\in\Theta$. Hence
\[
K\in\ker\operatorname{Ext}_{\mathcal A}^1(\Theta,-)
=\mathcal T.
\]

By the hypothesis on $Z$, we now have
$\operatorname{Ext}_{\mathcal A}^1(Z,K)=0$.
Consequently, the above short exact sequence splits,
so $T^0\cong K\oplus Z$.
Thus $Z\in\add\Theta$, as required.
\end{proof}



\subsection{Infinite rank affine Lie algebras and their quantization}



In this section we recall from \cite{kac1990infinite,Levendorsky:1991eh,mansuy2015extremal} the definition of the infinite rank affine Lie algebra  $\mathfrak{sl}_{\infty}$ and its quantization.

    Let \(I\) be a nonempty index set. An integer matrix \(A=(a_{ij})_{i,j\in I}\) is called a \emph{generalized Cartan matrix} if it satisfies:
\[ a_{ii}=2,\quad a_{ij}\le 0\ (i\ne j),\quad a_{ij}=0 \iff a_{ji}=0.
\]
The Kac--Moody algebra \(\mathfrak g(A)\) is defined as the quotient of the free Lie algebra on generators \(\{e_i,f_i,h_i\mid i\in I\}\) by the maximal graded ideal intersecting the Cartan subalgebra trivially \cite{kac1990infinite}. The standard presentation of \(\mathfrak g(A)\) is then given by:
\[
\begin{aligned}
&[h_i,h_j]=0;\quad[h_i,e_j]=a_{ij}e_j;\quad 
[h_i,f_j]=-a_{ij}f_j;\quad
[e_i,f_j]=\delta_{ij}h_i;\\
&(\operatorname{ad}_{e_i})^{1-a_{ij}}e_j=0 \quad (i\ne j);\quad
(\operatorname{ad}_{f_i})^{1-a_{ij}}f_j=0 \quad (i\ne j).
\end{aligned}
\]

Let $\mathfrak{gl}_{\infty}$ be the Lie algebra of all complex matrices $C=(c_{ij})_{i,j\in\mathbb{Z}}$ with only finitely many nonzero entries, and set 
$\mathfrak{sl}_{\infty}=\{C\in\mathfrak{gl}_{\infty}\mid \operatorname{tr} C=0\}.$
In fact, $\mathfrak{sl}_{\infty}$ is isomorphic to the Kac--Moody algebra $\mathfrak{g}(A_{\infty}^{\infty})$, where \(A_{\infty}^{\infty}\) is the infinite Cartan matrix with entries
\[
a_{ij}=
\begin{cases}
2, & i=j,\\
-1, & |i-j|=1,\\
0, & |i-j|>1,
\end{cases}
\qquad i,j\in\mathbb Z.
\]


\begin{definition}[{\cite[Def.2.1]{mansuy2015extremal}}]\label{Uqrelation}
	Let $v$ denote an indeterminate and let $\mathbb{Q}(v)$ denote the fraction field of the integral Laurent polynomial ring $\mathbb{Z}[v,v^{-1}]$. The quantum group  \( \mathcal{U}_v(\mathfrak{sl}_\infty) \) is the \( \mathbb{Q}(v) \)-algebra presented by generators
	\[
	E_i,\ F_i,\ K_i,\ K_i^{-1}\ \ (i \in \mathbb{Z})
	\]
	and relations for $i,\ j\in \Z$:
	\begin{enumerate} 
		\item \( K_i K_j = K_j K_i \), \( K_i K_i^{-1} = 1 \);
		\item \( K_i E_j = v^{a_{ij}} E_j K_i \);
		\item \( K_i F_j = v^{-a_{ij}} F_j K_i \);
		\item \( E_i E_j = E_j E_i \), \( F_i F_j = F_j F_i \) when \( |i - j| > 1 \);
		\item \( E_i F_j - F_j E_i = \delta_{i,j} \frac{{K}_i -K_i^{-1}}{v - v^{-1}} \);
		\item \( E_i^2 E_j - (v + v^{-1}) E_i E_j E_i + E_j E_i^2 = 0 \) when \( |i - j| = 1 \);
		\item \( F_i^2 F_j - (v + v^{-1}) F_i F_j F_i + F_j F_i^2 = 0 \) when \( |i - j| = 1 \).
	\end{enumerate}
\end{definition}

Let \( \mathcal{U}^+_v(\mathfrak{sl}_\infty) \) (\emph{respectively}, \( \mathcal{U}^-_v(\mathfrak{sl}_\infty) \), \( \mathcal{U}^0_v(\mathfrak{sl}_\infty) \)) be the subalgebra of \( \mathcal{U}_v(\mathfrak{sl}_\infty) \) generated by the \( E_i \) (\emph{respectively}, by the \( F_i \), by the \(K_{i}^{\pm1}\)). We have a triangular decomposition of \( \mathcal{U}_v(\mathfrak{sl}_\infty) \):

\begin{theorem}[\cite{lusztig2010introduction}]
	We have an isomorphism of vector spaces
	\[
	\mathcal{U}_v(\mathfrak{sl}_\infty) \cong \mathcal{U}^+_v(\mathfrak{sl}_\infty) \bigotimes_{\Q(v)} \mathcal{U}^0_v(\mathfrak{sl}_\infty) \bigotimes_{\Q(v)} \mathcal{U}^-_v(\mathfrak{sl}_\infty).
	\]
\end{theorem}

The Lie algebra $\mathfrak{sl}_{+\infty}$ and its quantization $\mathcal{U}_v(\mathfrak{sl}_{+\infty})$ are defined similarly, with the indexing set of the generators from $\mathbb{Z}$ replaced by $\mathbb{N}^+$.

\subsection{Ringel--Hall algebras and Semi-derived Ringel--Hall algebras}\label{sectionSHD}

In this section, let \( \mathbf{k} = \mathbb{F}_q \) be a finite field of \( q \) elements, and  $\sqq=\sqrt{q}$. Let \( \mathcal{A} \) be an essentially small hereditary exact category over \( \mathbf{k} \). Assume that \( \mathcal{A} \) is finitary, that is,
\[
|\operatorname{Hom}_\mathcal{A}(M, N)| < \infty, \quad |\operatorname{Ext}_\mathcal{A}^1(M, N)| < \infty, \ \forall M, N \in \mathcal{A}.
\]

Let \( \operatorname{Iso}(\mathcal{A}) \) be the set of isomorphism classes in \( \mathcal{A} \). We use \( [M] \) to denote the isomorphism class of an object \( M \). Given objects $A, B, M \in \ca$, define $\Ext^1_\ca(A,B)_{M}\subseteq \Ext^1_{\ca}(A,B)$ to be the subset parametrizing extensions with the middle term isomorphic to $M$. The (dual) \textit{Ringel--Hall algebra} (or \textit{Hall algebra} for short) \( \ch(\mathcal{A}) \) of \( \mathcal{A} \) is defined to be the \( \mathbb{Q} \)-vector space with the basis \( \{ [M] \mid [M] \in \operatorname{Iso}(\mathcal{A}) \} \), endowed with the multiplication defined by (see \cite{lu2021semi})
\[
[A] \diamond [B] = \sum_{[M] \in \operatorname{Iso}(\mathcal{A})} \frac{|\Ext_\ca^1(A,B)_M|}{|\Hom_\ca(A,B)|}[M],\, \forall A, B \in \mathcal{A}.
\]
It is well known that the algebra $\ch(\mathcal{A})$ is associative and unital. 

Let $\mathrm{K}_{0}(\mathcal{A})$ be the Grothendieck group of $\mathcal{A}$. For any $A\in\mathcal{A}$, we denote by $\widehat{A}$ the corresponding element in $\mathrm{K}_{0}(\mathcal{A})$. We also use $\langle -,-\rangle$ to denote the multiplicative Euler form of $\mathcal{A}$, i.e.,
\[  \langle\widehat{A},\widehat{B}\rangle =\dfrac{|\Hom_{\mathcal{A}}(A,B)|}{|\Ext^1_{\mathcal{A}}(A,B)|}, \text{ for any }A,\,B\in\mathcal{A}. 
\]
The \textit{twisted Ringel--Hall algebra} $\widetilde{\ch}(\mathcal{A})$ is the $\Q(\sqq)$-vector space with the same basis as $\ch(\mathcal{A})$,  equipped with the twisted multiplication:
\[[A]*[B]=\sqrt{{\langle \widehat{A},\widehat{B} \rangle}}[A]\diamond [B].\]

Denote by $\cc_{\Z_2}(\ca)$ the exact category of $\Z_2$-graded complexes of $\ca$ and by $\cc_{\Z_2, ac}(\ca)$ the full subcategory of $\cc_{\Z_2}(\ca)$ consisting of acyclic complexes. 
For any object $X\in\mathcal{A}$, there are four objects in $\mathcal{C}_{\mathbb{Z}_{2}}(\mathcal{A})$ associated to $X$:
\[K_{X}:=(\begin{tikzcd}
	{X} & {X}
	\arrow["{1}", shift left, from=1-1, to=1-2]
	\arrow["{0}", shift left, from=1-2, to=1-1]
\end{tikzcd}), \quad K_{X}^*:=(\begin{tikzcd}
	{X} & {X}
	\arrow["{0}", shift left, from=1-1, to=1-2]
	\arrow["{1}", shift left, from=1-2, to=1-1]
\end{tikzcd}),\]
\[C_{X}:=(\begin{tikzcd}
	{0} & {X}
	\arrow[shift left, from=1-1, to=1-2]
	\arrow[shift left, from=1-2, to=1-1]
\end{tikzcd}), \quad C_{X}^*:=(\begin{tikzcd}
	{X} & {0}
	\arrow[shift left, from=1-1, to=1-2]
	\arrow[shift left, from=1-2, to=1-1]
\end{tikzcd}).
\]

Let $\ch(\cc_{\Z_2}(\ca))$ be the Ringel--Hall algebra of $\cc_{\Z_2}(\ca)$ over $\Q$, that is, $\ch(\cc_{\Z_2}(\ca))$ has a basis formed by the isoclasses $[M]$ of objects $M=\begin{tikzcd}
	{(M^0} & {M^1)}
	\arrow["{f^0}", shift left, from=1-1, to=1-2]
	\arrow["{f^1}", shift left, from=1-2, to=1-1]
\end{tikzcd} \in\cc_{\Z_2}(\ca)$.
Let $I_{\Z_2}$ be the two-sided ideal of $\ch(\cc_{\Z_2}(\ca))$ generated by all differences $[L]-[K\oplus M]$ if there exists a short exact sequence in $\cc_{\Z_2}(\ca)$ as follows with $K$ acyclic:
\begin{equation*}
	\label{eq:ideal}
	0 \longrightarrow K \longrightarrow L \longrightarrow M \longrightarrow 0.
\end{equation*}
Let $\ch(\cc_{\Z_2}(\ca))/I_{\Z_2}$ be the quotient algebra,
and 
\begin{align*}
	\label{multiset}
	S_{\Z_2}:=\{a[K] \in \ch(\cc_{\Z_2}(\ca))/I_{\Z_2} \mid  a \in \Q^\times, K\in\cc_{\Z_2,ac}(\ca)\},
\end{align*}
which is a right Ore and right reversible multiplicatively closed subset with the identity $[0]\in S_{\Z_2}$.
According to \cite[Prop.3.4]{lu2021semi}, the \textit{semi-derived Ringel-Hall algebra} of $\ca$, denoted by $\cs\cd\ch(\ca)$, is defined as the right localization of $\ch(\cc_{\Z_2}(\ca))/I_{\Z_2}$ with respect to $S_{\Z_2}$. 

Define the \textit{twisted semi-derived Ringel-Hall algebra} \(\tMH(\ca)\) to be the algebra obtained from \(\cs\cd\ch(\ca)\) by modifying the multiplication as follows:
\begin{align*}
[L]*[M]
&= \sqrt{\langle \widehat{L^{0}}, \widehat{M^{0}}\rangle\langle \widehat{L^{1}},\widehat{M^{1}} \rangle}\,[L]\diamond [M] \\
&= \sqrt{\langle \widehat{L^{0}}, \widehat{M^{0}}\rangle\langle \widehat{L^{1}},\widehat{M^{1}} \rangle}
\sum_{[X]\in \operatorname{Iso}(\cc_{\Z_2}(\ca))}
\frac{\lvert \Ext^1_{\cc_{\Z_2}(\ca)}(L,M)_X \rvert}
{\lvert \Hom_{\cc_{\Z_2}(\ca)}(L,M) \rvert}\,[X].
\end{align*}


Let $\ct_{\Z_2}(\ca)$ be the subalgebra of $\tMH(\ca)$ generated by $[K]^{\pm1}$ for all acyclic complexes $K$. Then $\ct_{\Z_2}(\ca)$ is a commutative algebra; see \cite[\S4.3]{lu2021semi}.
Moreover, $\ct_{\Z_2}(\ca)$ is isomorphic to the group algebra of the Grothendieck group $K_0(\cc_{\Z_2,ac}(\ca))$.

For any $\alpha\in K_0(\ca)$, there exist $A,B\in\ca$ such that $\alpha=\widehat{A}-\widehat{B}$, and we set
\begin{align*}
	K_\alpha:=[K_A]* [K_B]^{-1},\qquad 
    K_\alpha^*:=[K_A^*]*[K_B^*]^{-1}.
\end{align*}
Then $K_\alpha,\,K_\alpha^*$ are well-defined in $\tMH(\ca)$
; see \cite[\S3.4]{lu2021semi}.

It is well known that the maps
\begin{align*}
	R^+:\widetilde{\ch}(\ca)&\longrightarrow \tMH(\ca),\qquad\qquad R^-:\widetilde{\ch}(\ca)\longrightarrow \tMH(\ca),
	\\\notag
	[A]&\mapsto [C_A],\qquad\qquad\qquad\qquad\qquad [A]\mapsto [C_A^*],
\end{align*}
are algebra embeddings.
Moreover, we have the following triangular decomposition
\begin{align*}
	\tMH(\ca)\cong \widetilde{\ch}(\ca)\otimes \ct_{\Z_2}(\ca)\otimes \widetilde{\ch}(\ca).
\end{align*}

We have the following result of the structure of $\cs\cd\widetilde{\ch}(\mathcal{A})$:

\begin{theorem}[{\cite[Prop.4.5]{lu2021semi}}]\label{base:SDH}
	$\cs\cd\widetilde{\ch}(\mathcal{A})$ has a basis given by
\[\left\{ \left[ C_A \right] * \left[ C_B^* \right] * K_\alpha * K_\beta^* \mid [A], [B] \in \mathrm{Iso}(\mathcal{A}), \alpha, \beta \in K_0(\mathcal{A}) \right\}.\]
\end{theorem}

For any \( U, V \in \mathcal{A} \), define a group action of \( \operatorname{Aut}(U) \times \operatorname{Aut}(V) \) on \( \operatorname{Hom}_\mathcal{A}(U, V) \) via \( (s, t) \cdot g := t g s^{-1} \), where \( (s, t) \in \operatorname{Aut}(U) \times \operatorname{Aut}(V) \) and \( g \in \operatorname{Hom}_\mathcal{A}(U, V) \). Denote by $O_g$ the orbit of $g \in \operatorname{Hom}_\mathcal{A}(U, V)$, and let $\mathbf{O}$ be the set of $O_g$'s.
Then we have the following result.

\begin{lemma}[{\cite[Lem.4.7]{lu2021semi}}]\label{lem:CC*}
	Keep the notation as above. For any \( A, B\in \mathcal{A} \), in \( \cs\cd\widetilde{\ch}(\mathcal{A}) \), we have
	\[
	[C_{A}] * [C_{B}^*] = \sum_{\substack{O_g \in \mathbf{O}: \\ g \in \operatorname{Hom}_\mathcal{A}(A, B)}} |O_g| \frac{\sqrt{\langle \widehat{\operatorname{Coker}\, g}, \widehat{\operatorname{Im}\, g} \rangle}}{\sqrt{\langle \widehat{\operatorname{Ker}\, g}, \widehat{\operatorname{Im}\, g} \rangle}} [C_{\operatorname{Ker}\, g} \oplus C_{\operatorname{Coker}\, g}^*] * [K_{\operatorname{Im}\, g}^*], 
	\]
	\[
	[C_{A}^*] * [C_{B}] = \sum_{\substack{O_f \in \mathbf{O}: \\ f \in \operatorname{Hom}_\mathcal{A}(A, B)}} |O_f| \frac{\sqrt{\langle \widehat{\operatorname{Coker}\, f}, \widehat{\operatorname{Im}\, f} \rangle}}{\sqrt{\langle \widehat{\operatorname{Ker}\, f}, \widehat{\operatorname{Im}\, f} \rangle}} [C_{\operatorname{Ker}\, f}^* \oplus C_{\operatorname{Coker}\, f}] * [K_{\operatorname{Im}\, f}].
	\]
\end{lemma}

\begin{lemma}
	[\text{\cite[Lem.4.3]{lu2021semi}}]
	\label{lem:KC}
	For any $\alpha,\beta\in \mathrm{K}_0(\ca)$, $M\in \ca$, we have
	\begin{align*}
\big[K_\alpha,K_\beta\big]=&\big[K_\alpha,K_\beta^*\big]=\big[K_\alpha^*,K_\beta^*\big]=0,
		\\
		K_\alpha *[C_M]=&\sqrt{(\alpha,\widehat{M})}[C_M]* K_\alpha, \qquad \qquad K_\alpha *[C_M^*]= \Big(\sqrt{(\alpha,\widehat{M})}\Big)^{-1} [C_M^*]*K_\alpha,
		\\
		K_\alpha^* *[C_M]=&\Big(\sqrt{(\alpha,\widehat{M})}\Big)^{-1} [C_M]*K_\alpha^*,\qquad\quad K_\alpha^* *[C_M^*]=\sqrt{(\alpha,\widehat{M})}[C_M^*]*K_\alpha^*.
	\end{align*}
	where $(\widehat{A},\widehat{B})=\langle \widehat{A},\widehat{B} \rangle\langle \widehat{B},\widehat{A} \rangle$ for any $\widehat{A}$, $\widehat{B}\in  \mathrm{K}_0(\ca)$.
\end{lemma}

Let $\widetilde{\ch}^e(\ca)$ be the extended Hall algebra, which is defined as an extension of $\widetilde{\ch}(\ca)$ by adjoining symbols $k_\alpha$ for classes $\alpha\in K_0(\ca)$, and imposing relations
\begin{align*}
	k_\alpha*k_\beta= k_{\alpha+\beta},\qquad k_\alpha*[X]= \sqrt{(\alpha,\widehat{X})}[X]*k_\alpha.  
\end{align*}
Denote by $\cd\widetilde{\ch}(\ca)$ the Drinfeld double Hall algebra of $\ca$, which is defined on $\widetilde{\ch}^e(\ca)\otimes \widetilde{\ch}^e(\ca)$; see \cite{xiao1997drinfeld}. 
\begin{theorem}[{\cite[Theorem 4.9]{lu2021semi}}]
	\label{thm:SDH-DH-iso}
	The twisted semi-derived 
	Ringel--Hall algebra $\cs\cd\widetilde{\ch}(\ca)$ is isomorphic to the Drinfeld double Hall algebra $\cd\widetilde{\ch}(\ca)$ of $\ca$, by mapping 
	\begin{align*}
		& [C_X]\mapsto [X]\otimes 1,\qquad [C_X^*]\mapsto 1\otimes [X],\qquad \forall X\in\ca;
		\\
		& K_\alpha\mapsto k_\alpha\otimes 1,\qquad K_\alpha^*\mapsto 1\otimes k_\alpha,\qquad \forall \alpha\in K_0(\ca).
	\end{align*}
\end{theorem}

Following \cite{xiao1997drinfeld,burban2010composition,burbanelliptic}, the reduced double Hall algebra $\cd\widetilde{\ch}_{red}(\ca)$ is defined as the quotient of $\cd\widetilde{\ch}(\ca)$  by the ideal generated by $k_\alpha\otimes 1-1\otimes k_\alpha^{-1}$ ($\alpha\in K_0(\ca)$). Correspondingly, the reduced semi-derived Ringel--Hall algebra $\cs\cd\widetilde{\ch}_{red}(\ca)$ is the quotient of $\cs\cd\widetilde{\ch}(\ca)$ by the ideal generated by $K_\alpha*K_\alpha^{*}-1$ ($\alpha\in K_0(\ca)$). Then, as a consequence of Theorem \ref{thm:SDH-DH-iso}, we have 
\begin{align*}
	\label{eqn:isored}
	\cs\cd\widetilde{\ch}_{red}(\ca)\cong \cd\widetilde{\ch}_{red}(\ca).
\end{align*}

\section{Hereditary abelian categories related to the type $A_\infty$}\label{sect_3}
This section is devoted to describing two hereditary abelian categories related to the type $A_\infty$: $\mod_0^\Z \bfk [X]$ and $\repAsinf$. At the end of this section, we will prove that these two categories are derived equivalent. Throughout this section and the next, let $\bfk$ be an arbitrary field.  

\subsection{The category $\mod_0^\Z \bfk [X]$ } Let $Q$ be the Jordan quiver $\begin{tikzcd}[sep=tiny]
	\cdot
	\arrow["\alpha", from=1-1, to=1-1, loop, in=330, out=30, distance=5mm]
\end{tikzcd}$
  and let 
$\bfk[X]$ be the polynomial ring in $X$ over the field $\bfk$. Then there is an isomorphism between $\bfk[X]$ and the path algebra ${\bf{k}}Q$. 

Let $\operatorname{mod}_{0}(\bfk[X]_{(X)})$ be the category of finite-dimensional $\bfk[X]_{(X)}$-modules, \(\operatorname{rep}_{\mathbf{k}}^{\mathrm{nil}}(Q)\) be the category of finite-dimensional nilpotent representations of the Jordan quiver \(Q\), and $J(0,n)$ be the Jordan block with eigenvalue 0 of size $n$. Then there exists an equivalence:
\[\begin{aligned}
	\operatorname{mod}_{0}(\bfk[X]_{(X)})&\cong \rep_{\bfk}
    ^{\text{nil}}(Q); \quad	\bfk[X]/(X^n)&\mapsto
	\begin{tikzcd}
		{\mathbf{k}^n}
		\arrow["{J(0,n)}", from=1-1, to=1-1, loop, in=325, out=35, distance=10mm]
	\end{tikzcd}.
\end{aligned}
\]

The AR-quiver of $\operatorname{mod}_{0}(\bfk[X]_{(X)})$ has the following shape:
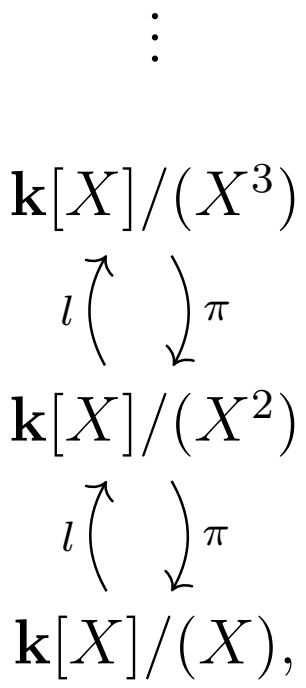
\[\begin{tikzcd}[sep=small]
	\vdots \\
	{\mathbf{k}[X]/(X^3)} \\
	\\
	{\mathbf{k}[X]/(X^2)} \\
	\\
	{\mathbf{k}[X]/(X)}
	\arrow["\pi", bend left=30, shift right=3pt, from=2-1, to=4-1]
	\arrow["l", bend left=30, shift left=3pt, from=4-1, to=2-1]
	\arrow["\pi", bend left=30, shift right=3pt, from=4-1, to=6-1]
	\arrow["l", bend left=30, shift left=3pt, from=6-1, to=4-1],
\end{tikzcd}\]
with the morphism $l:$ $$\bfk[X]/(X^n)\stackrel{X}{\longrightarrow}\bfk[X]/(X^{n+1});\quad f(X)+(X^n)\mapsto Xf(X)+(X^{n+1})$$ and the morphism $\pi:$ $$\bfk[X]/(X^{n+1})\longrightarrow \bfk[X]/(X^n); \quad f(X)+(X^{n+1})\mapsto f(X)+(X^{n}).$$ Such an AR-quiver is called a \textit{homogeneous tube}.

Now we consider the graded situation. Set $\deg(X)=1$. Then $\bfk[X]$ becomes a $\mathbb{Z}$-graded algebra. From covering theory, we know that the category $\modZokx$ of finite-dimensional $\mathbb{Z}$-graded $\bfk[X]$-modules is a hereditary abelian category, whose AR-quiver has the shape  $\mathbb{Z}A_{\infty}$. The \textit{degree shift} of a graded module $A$ is defined as $A(n)_{d}=A_{n+d}$, for any $d,\,n\in \mathbb{Z}$. 
The simple modules are given by $S=\bfk[X]/(X)$ and its degree shifts, denoted by $S_{i}:=S(i)$ for $i\in\mathbb{Z}$.
Each simple module has the following projective resolution
$$0\longrightarrow \bfk[X](i-1)\stackrel{X}{\longrightarrow} \bfk[X](i)\longrightarrow S_{i}\longrightarrow0.$$
Any indecomposable object in $\modZokx$ has the form $S_i^{(j)}=\bfk[X]/(X^j)(i)$ for $i\in\mathbb{Z}, j\in\mathbb{N}^+$, which means the object with top $S_{i}$ and length $j$. It is convenient to set $S_{i}^{(0)}=0$. We have $\tau S_{i}^{(j)}=S_{i-1}^{(j)}$ and the following almost split sequences for $j\geq 1$:
$$0\longrightarrow S_{i-1}^{(j)} \longrightarrow S_{i}^{(j+1)}\oplus S_{i-1}^{(j-1)} \longrightarrow S_{i}^{(j)} \longrightarrow 0. $$
The AR-quiver of the category $\modZokx$ has shape $\Z A_{\infty}$:
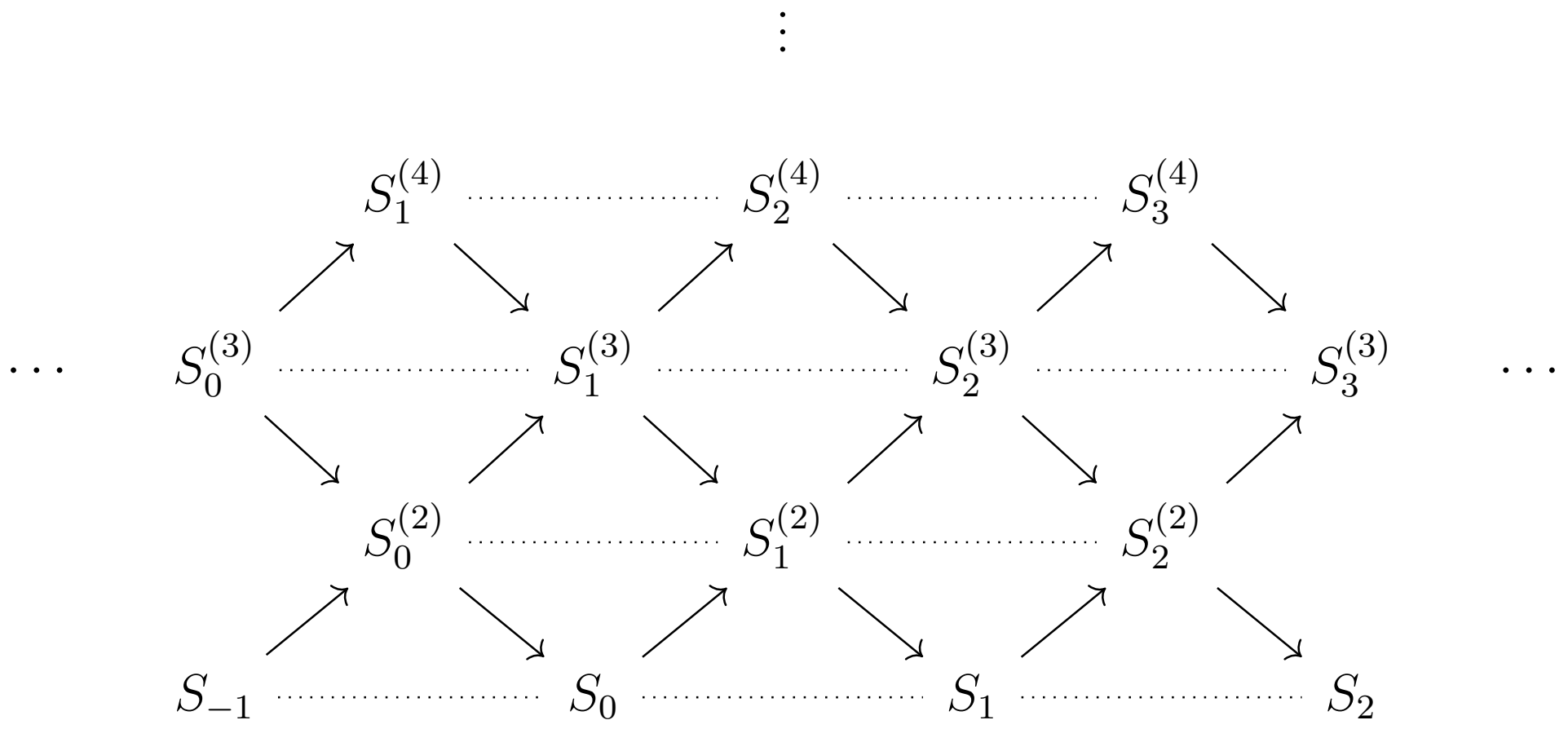
\[\begin{tikzcd}[column sep=small,row sep=scriptsize]
	&&&& \vdots \\
	&& {S_{1}^{(4)}} && {S_{2}^{(4)}} && {S_{3}^{(4)}} \\
	\cdots & {S_{0}^{(3)}} && {S_{1}^{(3)}} && {S_{2}^{(3)}} && {S_{3}^{(3)}} & \cdots \\
	&& {S_{0}^{(2)}} && {S_{1}^{(2)}} && {S_{2}^{(2)}} \\
	& {S_{-1}} && {S_{0}} && {S_{1}} && {S_{2}}
	\arrow[from=2-3, to=3-4]
    \arrow[dotted, no head, from=2-3, to=2-5]
    \arrow[dotted, no head, from=2-5, to=2-7]
	\arrow[from=2-5, to=3-6]
	\arrow[from=2-7, to=3-8]
	\arrow[from=3-2, to=2-3]
	\arrow[dotted, no head, from=3-2, to=3-4]
	\arrow[from=3-2, to=4-3]
	\arrow[from=3-4, to=2-5]
	\arrow[dotted, no head, from=3-4, to=3-6]
	\arrow[from=3-4, to=4-5]
	\arrow[from=3-6, to=2-7]
	\arrow[dotted, no head, from=3-6, to=3-8]
	\arrow[from=3-6, to=4-7]
	\arrow[from=4-3, to=3-4]
	\arrow[dotted, no head, from=4-3, to=4-5]
	\arrow[from=4-3, to=5-4]
	\arrow[from=4-5, to=3-6]
	\arrow[dotted, no head, from=4-5, to=4-7]
	\arrow[from=4-5, to=5-6]
	\arrow[from=4-7, to=3-8]
	\arrow[from=4-7, to=5-8]
	\arrow[from=5-2, to=4-3]
	\arrow[dotted, no head, from=5-2, to=5-4]
	\arrow[from=5-4, to=4-5]
	\arrow[dotted, no head, from=5-4, to=5-6]
	\arrow[from=5-6, to=4-7]
	\arrow[dotted, no head, from=5-6, to=5-8]
\end{tikzcd}\]

We list the following basic properties of the category $\modZokx$.
\begin{proposition}\label{SS} 	
For $i,\,j \in \mathbb{Z}$ and $k_{1},\,k_{2}\in\mathbb{N}^{+}$, 
\begin{itemize} 		
\item [(1)] $\Hom(S_{i}^{(k_1)}, S_{j}^{(k_2)})\neq 0$ 		
if and only if  $i\leq j$ and $k_2-k_1\leq j-i <k_2$. In this case, the Hom-space has dimension one.		 		
\item [(2)] $\Ext^1(S_{j}^{(k_2)}, S_{i}^{(k_1)})\neq 0$ 		
if and only if $i< j$ and $k_2-k_1< j-i\leq k_2$. 		
In this case, the Ext-space has dimension one, and the nonsplit extension has the following form 		
$$0\to S_{i}^{(k_1)}\to S_{i}^{(k_2-j+i)}\oplus S_{j}^{(k_1-i+j)} \to S_{j}^{(k_2)}\to 0.$$ 	
\end{itemize} 
\end{proposition} 
\begin{proof} 	
(1) $\Hom(S_{i}^{(k_1)}, S_{j}^{(k_2)})\neq 0$ if and only if there exists some $1\leq t\leq \min\{k_1,k_2\}$ and a decomposition $S_{i}^{(k_1)}\to S_{i}^{(t)} \to S_{j}^{(k_2)}$. 	
Hence $\text{soc}(S_{i}^{(t)} )=\text{soc}(S_{j}^{(k_2)})$. It follows that 	
$i-t=j-k_2$, i.e., $t=k_2-(j-i)$. Then the result follows immediately.

(2) The first part follows from (1) and Serre duality: $\Hom(X,Y)\cong D\Ext^1(Y,\tau X)$ for objects $X,\,Y\in \modZokx$ and $D(-):=\Hom_\bfk(-,\bfk)$. The remainder follows from the commutative pushout diagram below:
\begin{equation*}	
\begin{tikzcd}[sep=small]		
{S_{i}^{(k_1)}} & {S_{j}^{(k_{1}-i+j)}} & {S_{j}^{(j-i)}} \\		
{S_{i}^{(k_{2}-j+i)}} & {S_{j}^{(k_{2})}} & {S_{j}^{(j-i)}}		
\arrow[from=1-1, to=1-2]		
\arrow[from=1-1, to=2-1]		
\arrow[from=1-2, to=1-3]		
\arrow[from=1-2, to=2-2]		
\arrow[equals, from=1-3, to=2-3]		
\arrow[from=2-1, to=2-2]		
\arrow[from=2-2, to=2-3]	
\end{tikzcd}	
\qedhere
\end{equation*} 
\end{proof}

\subsection{The representation category $\repAsinf$}

We consider the category of finite-dimensional representations of the quiver
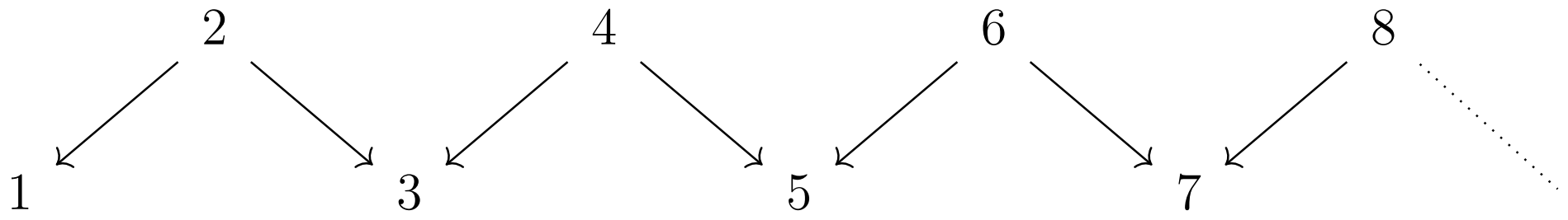
\[\begin{tikzcd}
& 2 && 4 && 6 && 8 \\
1 && 3 && 5 && 7 && {}
\arrow[from=1-2, to=2-1]
\arrow[from=1-2, to=2-3]
\arrow[from=1-4, to=2-3]
\arrow[from=1-4, to=2-5]
\arrow[from=1-6, to=2-5]
\arrow[from=1-6, to=2-7]
\arrow[from=1-8, to=2-7]
\arrow[dotted, no head, from=1-8, to=2-9]
\end{tikzcd}\]
of type $A_{\infty}$  with zigzag orientation, denoted by $\repAsinf$. Note that each such representation can be viewed as a representation of some finite quiver of type $A$. The explicit structure of $\repAsinf$ has been described in  \cite{reiten2001noetherianhereditarycategoriessatisfying}.  We briefly review it below. 

For any \(1\le n \le m\), let \(A_{n,m}\) be the interval representation given by \(V_i = k\) for \(n \le i \le m\) and \(V_i = 0\) otherwise, with identity maps along the internal arrows and zero maps on all other arrows.
The $A_{n,m}$ with $m$ odd are in the preprojective component, those with $m$ even are in the preinjective component and there are no other components. Then the $\mathrm{AR}$-quiver of the category $\repAsinf$ has the shape:

\[ \resizebox{\textwidth}{!}{
\begin{xy} 
	(-50,-10) *+^{\vdots},
	(50,-10) *+^{\vdots},
	(-80,0) *+{A_{55}} = "55",
	(-60,0) *+{\scalebox{1}{$A_{37}$}} = "37",
	(-40,0) *+{A_{19}} = "19",
	(20,0) *+{A_{1,10}} = "1,10",
	(40,0) *+{A_{28}} = "28",
	(60,0) *+{A_{46}} = "46",
	(-70,10) *+{A_{35}} = "35",
	(-50,10) *+{A_{17}} = "17",
	(-30,10) *+{A_{29}} = "29",
	(30,10) *+{A_{18}} = "18",
	(50,10) *+{A_{26}} = "26",
	(70,10) *+{A_{44}} = "44",
	(-80,20) *+{A_{33}} = "33",
	(-60,20) *+{A_{15}} = "15",
	(-40,20) *+{A_{27}} = "27",
    (-20,20) *+{\cdots},
	(0,20) *+{\cdots},
	(20,20) *+{A_{38}} = "38",
	(40,20) *+{A_{16}} = "16",
	(60,20) *+{A_{24}} = "24",
	(-70,30) *+{A_{13}} = "13",
	(-50,30) *+{A_{25}} = "25",
	(-30,30) *+{A_{47}} = "47",
	(30,30) *+{A_{36}} = "36",
	(50,30) *+{A_{14}} = "14",
	(70,30) *+{A_{22}} = "22",
	(-80,40) *+{A_{11}} = "11",
	(-60,40) *+{A_{23}} = "23",
	(-40,40) *+{A_{45}} = "45",
	(20,40) *+{A_{56}} = "56",
	(40,40) *+{A_{34}} = "34",
	(60,40) *+{A_{12}} = "12",
	%
	"11", {\ar@{-}"13"},
    "11", {\ar@{.}"23"},
	"23", {\ar@{-}"13"},
    "23", {\ar@{.}"45"},
	"23", {\ar@{-}"25"},
	"45", {\ar@{-}"25"},
	"45", {\ar@{-}"47"},
	"56", {\ar@{-}"36"},
    "56", {\ar@{.}"34"},
	"34", {\ar@{-}"36"},
    "34", {\ar@{.}"12"},
	"34", {\ar@{-}"14"},
	"12", {\ar@{-}"14"},
	"12", {\ar@{-}"22"},
	"33", {\ar@{-}"13"},
	"15", {\ar@{-}"13"},
	"15", {\ar@{-}"25"},
	"27", {\ar@{-}"25"},
	"27", {\ar@{-}"47"},
	"38", {\ar@{-}"36"},
	"16", {\ar@{-}"36"},
	"16", {\ar@{-}"14"},
	"24", {\ar@{-}"14"},
	"24", {\ar@{-}"22"},
	"33", {\ar@{-}"35"},
	"15", {\ar@{-}"35"},
	"15", {\ar@{-}"17"},
	"27", {\ar@{-}"17"},
	"27", {\ar@{-}"29"},
	"38", {\ar@{-}"18"},
	"16", {\ar@{-}"18"},
	"16", {\ar@{-}"26"},
	"24", {\ar@{-}"26"},
	"24", {\ar@{-}"44"},
	"55", {\ar@{-}"35"},
	"37", {\ar@{-}"35"},
	"37", {\ar@{-}"17"},
	"19", {\ar@{-}"17"},
	"19", {\ar@{-}"29"},
	"1,10", {\ar@{-}"18"},
	"28", {\ar@{-}"18"},
	"28", {\ar@{-}"26"},
	"46", {\ar@{-}"26"},
	"46", {\ar@{-}"44"},
    "13", {\ar@{.}"25"},
    "25", {\ar@{.}"47"},
    "36", {\ar@{.}"14"},
    "14", {\ar@{.}"22"},
    "33", {\ar@{.}"15"},
    "15", {\ar@{.}"27"},
    "38", {\ar@{.}"16"},
    "16", {\ar@{.}"24"},
    "35", {\ar@{.}"17"},
    "18", {\ar@{.}"26"},
    "26", {\ar@{.}"44"},
    "55", {\ar@{.}"37"},
    "37", {\ar@{.}"19"},
    "1,10", {\ar@{.}"28"},
    "28", {\ar@{.}"46"},
    "17", {\ar@{.}"29"},
\end{xy} 
} \]	

\begin{proposition}\label{deqsinf}
    The categories $\repAsinf $ and $\modZokx$ are derived equivalent. 
\end{proposition}

\begin{proof}
    Let 
    \[\Theta' := \left\{ S_i^{(k)} \in \modZokx \;\middle|\; \max\{2i,1\}\leq k\leq 2i+1, \; i\in\mathbb{N} \right\}\] be a slice in the AR-quiver of $\modZokx$.
    We claim that $\Theta'$ is a tilting class in $\modZokx$. In fact, the first two conditions $(a)$ and $(b)$ of Def.\ref{tilting class} follow from Prop.\ref{SS}, and the condition $(c)$ is straightforward. Then there is a split torsion pair $(\mathcal{T}',\mathcal{F}')$ in $\modZokx$ induced by $\Theta'$, where
    \[ \mathcal{T}'=
    \add\{\tau^j \Theta'\;|\; j\leq 0\}
\text{ and } 
 \mathcal{F}'=
    \add\{\tau^j \Theta'\;|\; j> 0\}.\]
    By Lem.\ref{lemderivedeq}, we obtain a hereditary abelian category by tilting $\modZokx$ with respect to $(\mathcal{T}',\mathcal{F}')$, 
which is equivalent to $\repAsinf$. The proof is complete. 
\end{proof}

\begin{remark}\label{hs:S}
    Moreover, Prop.~\ref{SS} also shows that $\Theta'$ is two-sided hom-support finite, and hence $\add\Theta'$ is functorially finite by Lem.\ref{lem:hom-support}.
\end{remark}

\section{Hereditary abelian categories related to the type $A_{\infty}^{\infty}$}\label{sect_4}

In this section, we introduce some hereditary abelian categories related to the type $A_{\infty}^{\infty}$:
 $\cohP$, $\repAdinf$, and $\repAdinf(p_1,p_2)$. In the end, we prove that they are also derived equivalent.

\subsection{The category $\coh\mathbb{P}^1_{\text{gr}}$}\label{sectionH}

Let $\bS=\bfk[X_1,X_2]$ be the polynomial ring in two variables over $\bfk$. 
Define $\deg(X_1)=(1,0)=:\varepsilon_1$ and $\deg(X_2)=(0,1)=:\varepsilon_2$. Then $\bS$ becomes a $\mathbb{Z}^2$-graded algebra, and
there is a graded free module $\bS(a,b)$ for any $(a,b)\in\bL$, namely $\bS(a,b)_{(a',b')}=\bS_{(a+a',b+b')}$.

Consider the following quotient category by using Serre's construction $$\mathscr{H}:=\coh\mathbb{P}^1_{\text{gr}}:=\frac{\mod^{\bL}\bS}{\mod^{\bL}_0\bS}.$$
Let $\pi:\mod^{\bL}\bS\to \mathscr{H}$ be the quotient
functor, and denote the image of the graded free module $\bS(a,b)$ by $\co(a,b)=\co(a\varepsilon_1+b\varepsilon_2)$, for any $(a,b)\in\bL$, called line bundles on $\mathscr{H}$.

Let $\mathscr{H}_0$ denote the full subcategory of $\mathscr{H}$ consisting of all objects of finite length, and let $\mathscr{H}_+$ denote the full subcategory of $\mathscr{H}$ consisting of all objects having no
simple subobjects. 

Note that the only homogeneous prime ideals of height one are $(X_1)$ and $(X_2)$ in $\bS$. We denote by $\mathscr{H}_{x_i}$ the full subcategory of $\mathscr{H}$ consisting of objects that are concentrated in $(X_i)$, for $i=1,2$. 

For $i=1,2$, let $S_{i,0}$ be the unique simple sheaf concentrated at the point $(X_i)$ satisfying that $\Hom(\co, S_{i,0})\neq 0$, where $\co:=\co(0,0)$. Let $\tau$ be the autoequivalence
of $\mathscr{H}$ induced by the grading shift $(-1,-1)$, i.e. $$\tau(\co(a_1\varepsilon_1+a_2\varepsilon_2))=\co((a_1-1)\varepsilon_1+(a_2-1)\varepsilon_2)\text{, and } \tau(S_{i,j}^{(k)})=S_{i,j-1}^{(k)},$$ where $S_{i,j}^{(k)}$ denotes the torsion sheaf with top $S_{i,j}:=\tau^{-j}S_{i,0}$ and length $k$. Then any indecomposable object in $\mathscr{H}_{x_i}$ has the form $S_{i,j}^{(k)}$ for $j\in\mathbb{Z}$ and $k\geq 1$. Moreover, $\{S_{i,j}\mid  j\in\Z\}$ is a complete set of pairwise non-isomorphic simple sheaves in the category $\mathscr{H}_{x_i}$.

For $i=1,2$ and $j\in\mathbb{Z}$, multiplication by $X_i$ yields the short exact sequence
$$0\longrightarrow \co((j-1)\varepsilon_i)\stackrel{X_i}{\longrightarrow} \co(j\varepsilon_i)\longrightarrow S_{i,j}\longrightarrow0,$$
 where $\End(S_{i,j})\cong \bfk$ and $S_{i,j}(a_1\varepsilon
_1+a_2\varepsilon
_2)=S_{i,j+a_i}$ for any $(a_1,a_2)\in
\bL$.

We collect the fundamental properties of the category, for the proofs we refer to \cite{lenzing2006hereditaryEuler}.

\begin{proposition}
	\label{fundmental property}
    \begin{itemize}
		\item[(1)] $\mathscr{H}$ is a connected, noetherian hereditary abelian $\mathbf{k}$-category, which is Ext-finite, meaning that all morphism and extension spaces in $\mathscr{H}$ are finite
dimensional $\mathbf{k}$-vector spaces, and satisfies Serre duality $$D \Ext^1(X, Y) \cong \Hom(Y, \tau X).$$ 
		
		
		
		\item[(2)] Each indecomposable object from $\mathscr{H}$ either belongs to $\mathscr{H}_0$ or to
		$\mathscr{H}_+$, and there are no nonzero morphisms from  $\mathscr{H}_0$ to $\mathscr{H}_+$. 
		
		\item[(3)] Each indecomposable object in 
		$\mathscr{H}_+$ is a line bundle, and the AR-quiver of $\mathscr{H}_+$ has the shape  $\mathbb{Z} A_{\infty}^{\infty}$.
		
		\item[(4)] $\mathscr{H}_0$ 
		consists of two $\Ext$-orthogonal connected components $\mathscr{H}_{x_1}$ and $ \mathscr{H}_{x_2}$, and each $\mathscr{H}_{x_i}$ is equivalent to the $\mathbb{Z}$-graded nilpotent representation category $\mod^{\Z}_{0}\bfk[X]$, hence the AR-quiver of $\mathscr{H}_{x_i}$ has shape  $\mathbb{Z} A_{\infty}$.
	\end{itemize}
\end{proposition}

 Prop.\ref{SS} can be similarly applied to the subcategory $\mathscr{H}_0$. We then proceed to describe the other Hom and Ext relations in $\mathscr{H}$. 
\begin{proposition}\label{homomorphism formula}	 	
\begin{itemize}		 		
\item [(1)] $\Hom(\co(a_1\varepsilon_1+a_2\varepsilon_2), \co(b_1\varepsilon_1+b_2\varepsilon_2))\neq 0$ if and only if $a_1\leq b_1$ and $a_2\leq b_2$. In this case, the Hom-space has dimension one.				 		
\item [(2)] $\Hom(\co(a_1\varepsilon_1+a_2\varepsilon_2), S_{i,j}^{(k)})\neq 0$		 		
if and only if  $0\leq j-a_i<k$. In this case, the Hom-space has dimension one.\end{itemize}   
\end{proposition} 
\begin{proof}	 	
(1) $\Hom(\co(a_1\varepsilon_1+a_2\varepsilon_2), \co(b_1\varepsilon_1+b_2\varepsilon_2))\cong \bS_{(b_1-a_1,b_2-a_2)}\neq 0$ if and only if $a_i\leq b_i$ for $i=1,2$, and $X_1^{b_1-a_1}X_2^{b_2-a_2}$ is a basis of the (non-zero) Hom-space.		 	

(2) $\Hom(\co(a_1\varepsilon_1+a_2\varepsilon_2), S_{i,j}^{(k)})\neq 0$ if and only if there exists $1\leq t\leq  k$ and a decomposition	 	
$\co(a_1\varepsilon_1+a_2\varepsilon_2) \twoheadrightarrow
S_{i,a_i}^{(t)} \hookrightarrow S_{i,j}^{(k)}$.	 	
Hence $\text{soc}(S_{i,a_i}^{(t)})=\text{soc}(S_{i,j}^{(k)})$. It follows that	 	
$a_i-t=j-k$, i.e., $t=k-(j-a_i)$. Moreover, $ \Hom(\co(a_1\varepsilon_1+a_2\varepsilon_2),S_{i,j}^{(k)})\cong\Hom(\co(a_1\varepsilon_1+a_2\varepsilon_2),S_{i,a_i})$. Then the result follows immediately.
\end{proof}

\begin{proposition}\label{extension formula}	 	
\begin{itemize}		 		
\item [(1)] $\Ext^1(\co(b_1\varepsilon_1+b_2\varepsilon_2), \co(a_1\varepsilon_1+a_2\varepsilon_2))\neq 0$ if and only if $a_1< b_1$ and $a_2<b_2$. In this case, the Ext-space has dimension one, and the nonsplit extension is given by		 		
$$0\to \co(a_1\varepsilon_1+a_2\varepsilon_2)\to \co(a_1\varepsilon_1+b_2\varepsilon_2)\oplus \co(b_1\varepsilon_1+a_2\varepsilon_2) \to \co(b_1\varepsilon_1+b_2\varepsilon_2)\to 0.$$				 		
\item [(2)] $\Ext^1( S_{i,j}^{(k)},\co(a_1\varepsilon_1+a_2\varepsilon_2))\neq 0$		 		
if and only if  $0<j-a_i\leq k$. In this case, the Ext-space has dimension one, and the nonsplit extension is given by		 		
$$0\to \co(a_1\varepsilon_1+a_2\varepsilon_2)\to \co(a_1\varepsilon_1+a_2\varepsilon_2+t\varepsilon_i)\oplus S_{i,a_i}^{(k-t)} \to S_{i,j}^{(k)}\to 0,$$		 		
where $t=j-a_i$.	 	
\end{itemize} 
\end{proposition}
\begin{proof}	 	
The first part of (1) and (2) follow from Prop.\ref{homomorphism formula} and Serre duality, and the short exact sequences follow from the following  commutative pushout diagrams  		 	
\begin{align*} \xymatrix{\co(a_1\varepsilon_1+a_2\varepsilon_2)\ar[r]^{X_1^{b_1-a_1}}\ar[d]_{X_2^{b_2-a_2}}	&\co(b_1\varepsilon_1+a_2\varepsilon_2)\ar[r] \ar[d] &S_{1,b_1}^{(b_1-a_1)}\ar@{=}[d]\\			 			
\co(a_1\varepsilon_1+b_2\varepsilon_2)\ar[r]\ar[d]&			 			
\co(b_1\varepsilon_1+b_2\varepsilon_2)\ar[r] \ar[d]&S_{1,b_1}^{(b_1-a_1)}\\			 			
S_{2,b_2}^{(b_2-a_2)}\ar@{=}[r]&S_{2,b_2}^{(b_2-a_2)}		 		
}	 	
\end{align*}	and	
\begin{align*}
\xymatrix{
\co(a_1\varepsilon_1+a_2\varepsilon_2-(k-t)\varepsilon_i)\ar@{=}[r] \ar[d]&\co(a_1\varepsilon_1+a_2\varepsilon_2-(k-t)\varepsilon_i)\ar[d]\\
\co(a_1\varepsilon_1+a_2\varepsilon_2)\ar[r]\ar[d]	&\co(a_1\varepsilon_1+a_2\varepsilon_2+t\varepsilon_i)\ar[r] \ar[d] &S_{i,j}^{(t)}\ar@{=}[d]\\		 		
S_{i,a_i}^{(k-t)}\ar[r]&S_{i,j}^{(k)}\ar[r] &S_{i,j}^{(t)}	 	
} 
\end{align*} 
where $t=j-a_i$. Then the proof is complete. \end{proof}

\subsection{The representation category $\repAdinf$ }\label{sectionAtwoinfty}

First, we consider the category $\repAdinf$ of finite-dimensional representations of the quiver
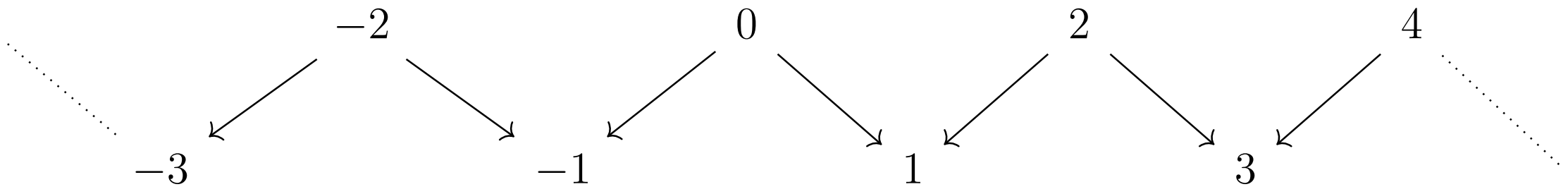
\[\begin{tikzcd}
	{} && {-2} && 0 && 2 && 4 \\
	& {-3} && {-1} && 1 && 3 && {}
	\arrow[dotted, no head, from=1-1, to=2-2]
	\arrow[from=1-3, to=2-2]
	\arrow[from=1-3, to=2-4]
	\arrow[from=1-5, to=2-4]
	\arrow[from=1-5, to=2-6]
	\arrow[from=1-7, to=2-6]
	\arrow[from=1-7, to=2-8]
	\arrow[from=1-9, to=2-8]
	\arrow[dotted, no head, from=1-9, to=2-10]
\end{tikzcd}\]
of type $A_{\infty}^{\infty}$ with a zigzag orientation. We also use the same notations as in the case $\repAsinf$ for indecomposable representations.

Recall from \cite[III 3.1]{reiten2001noetherianhereditarycategoriessatisfying}, the preprojective component of $\repAdinf$ contains the $A_{n,m}$ with $m,n$ odd, and the preinjective component contains those $m,n$ even, where $m,n\in \mathbb{Z}$. Its regular part consists of two $\mathbb{Z}A_{\infty}$--components: one containing $A_{n,m}$ with $n$ even and $m$ odd, and the other containing $A_{n,m}$ with $n$ odd and $m$ even.

Their corresponding exact sequences can be obtained from the established quiver of type $A_{n}$. The following lemma provides the general structure of these exact sequences, for a detailed proof, we refer to \cite[Prop.3.4, Thm.6.8]{barnard2023cambrian}.

\begin{lemma}\label{extA}
	For $i,j,k,l\in\mathbb{Z}$ satisfying $i\leq j$ and $k\leq l$, if $\Ext^1(A_{k,l},A_{i,j})\neq 0$, then the Ext-space has dimension one, and there are three cases:
	\begin{itemize}
		\item [(1)] For $k\le j$ and $i\le l$, there is a short exact sequence:
		\[0\longrightarrow A_{i,j} \longrightarrow A_{i,l} \oplus A_{k,j} \longrightarrow A_{k,l} \longrightarrow 0 \]
		\item [(2)] For $j$ odd and $k=j+1$, there is a short exact sequence:
		\[0\longrightarrow A_{i,j} \longrightarrow A_{i,l}  \longrightarrow A_{k,l} \longrightarrow 0. \]
		\item [(3)]  For $i$ odd and $l=i-1$, there is a short exact sequence:
		\[0\longrightarrow A_{i,j} \longrightarrow A_{k,j}  \longrightarrow A_{k,l} \longrightarrow 0. \]
	\end{itemize} 
    Consequently, we have
	\[
	\Ext^1(A_{j,j},A_{i,i})=\begin{cases}
		\mathbf{k}, \quad &\text{ if i is odd and } j=i\pm 1.  \\
		0,\quad &\text{otherwise}.
	\end{cases}
	\]
\end{lemma}

Indeed, the above lemma is also applicable to the category \(\repAsinf\) if one replaces the set of indices \(\mathbb Z\) by \(\mathbb N^+\).

Denote by $Q(p_{1},p_{2})$ the following quiver of type $A_{\infty}^{\infty}$ with a generalized-zigzag orientation of type $(p_{1},p_{2})$:
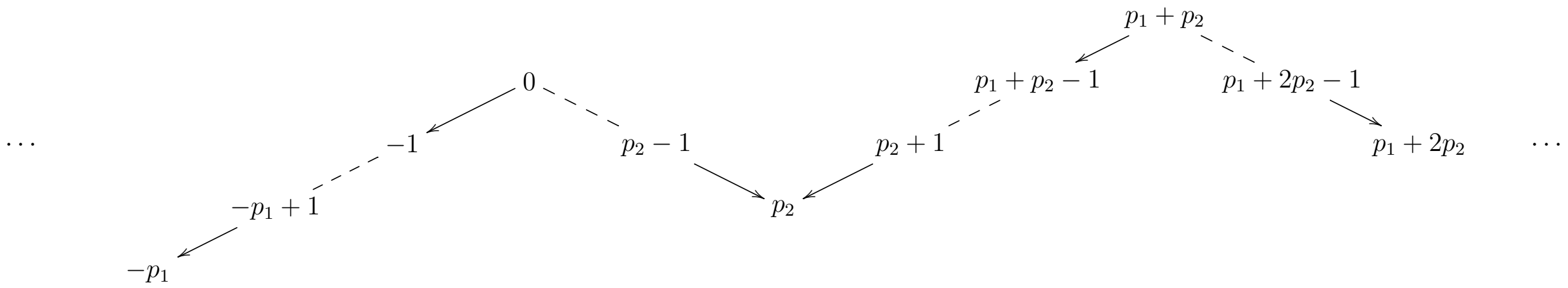
\[ \resizebox{\textwidth}{!}{
	\begin{xy}
		(0,30) *+{\cdots},
		(20,10) *+{-p_{1}} = "-p",
		(40,20) *+{-p_{1}+1} = "-p+1",
		(60,30) *+{-1} = "-1",
		(80,40) *+{0} = "0",
		(100,30) *+{p_{2}-1} = "q-1",
		(120,20) *+{p_{2}} = "q",
		(140,30) *+{p_{2}+1} = "q+1",
		(160,40) *+{p_{1}+p_2-1} = "pq-1",
		(180,50) *+{p_1+p_2} = "pq",
		(200,40) *+{p_1+2p_{2}-1} = "p2q-1",
		(220,30) *+{p_1+2p_{2}} = "p2q",
		(240,30) *+{\cdots},
		"0", {\ar@{->}"-1"},
		"0", {\ar@{--}"q-1"},
		"-1", {\ar@{--}"-p+1"},
		"-p+1", {\ar@{->}"-p"},
		"q-1", {\ar@{->}"q"},
		"q+1", {\ar@{->}"q"},
		"pq-1", {\ar@{--}"q+1"},
		"pq", {\ar@{->}"pq-1"},
		"pq", {\ar@{--}"p2q-1"},
		"p2q-1", {\ar@{->}"p2q"},
\end{xy}}
\]
The category $\repAdinf(p_{1},p_{2})$ of finite-dimensional representations of $Q(p_1,p_2)$ has a structure  analogous to $\repAdinf$ (i.e. $\repAdinf(1,1)$), the difference being that the projective objects are determined by $Q(p_1,p_2)$; see \cite[Theorem 5.17]{BautistaLiuPaquette2013representation}.

 \subsection{Proof of Theorem \ref{thmB}}

 \begin{proposition}\label{deqdinf}
     The categories $\repAdinf(p_{1},p_{2}) $ and $\coh\mathbb{P}^1_{\mathrm{gr}}$ are derived equivalent.
 \end{proposition}
 \begin{proof}
  Let $\sigma$ be the bijection on $\bL$ defined by $\sigma(\vx)=\vx+(p_1\varepsilon_1-p_2\varepsilon_2)$ for any $\vx\in\bL$.
 	 Denote by 
 	 $J_0=\{a_i\varepsilon_i\mid 0\le a_i\le p_i,\ i=1,2\}$, and set $J=\bigcup\limits_{n\in\mathbb{Z}} \sigma^n J_0$. Let $\mathcal{T}=\{\co(\vx), \vx\in J\}$. Observe that the indecomposable objects in $\mathcal{T}$ form a slice in the AR-quiver of $\coh\mathbb{P}^1_{\text{gr}}$. Then the conditions (a) and (b) of Def.\ref{tilting class} of tilting class follow from Prop.\ref{homomorphism formula} and Prop.\ref{extension formula}.
 	 
 	 For any $\vx\in J$, assume $\vx\in \sigma^n J_0$ for some $n\in\mathbb{Z}$.
 	 By construction we see that any $\vec{y}\in J$ with $\Hom(\co(\vx), \co(\vy))\neq 0$ belongs to $\sigma^n J_0$, which is a finite set. Similarly, there are only finitely many $\vec{z}$ (which belong to $\sigma^m J_0$ for $m=n$ or $n\pm1$) satisfying 
 	 $\Hom(\co(\vec{z}), \co(\vx))\neq 0$.
 	 Then $\mathcal{T}$ is locally bounded, and hence forms a tilting class. The proof of the derived equivalence between $\cohP$ and $\repAdinf(p_{1},p_{2}) $ is similar to Prop.\ref{deqsinf}.\qedhere
 \end{proof}

 \begin{remark}
     Moreover, Props.\ref{fundmental property} and \ref{homomorphism formula} show that $\mathcal T$ is two-sided hom-support finite. Indeed, the assertion for line bundles follows from Prop.\ref{homomorphism formula}(1), while for a torsion object it follows from Prop.\ref{homomorphism formula}(2) together with $\operatorname{Hom}(\mathcal H_0,\mathcal H_+)=0$.
 \end{remark}

More generally, the conclusions of Prop.\ref{deqsinf} and Prop.\ref{deqdinf} can
be analogously extended to the quiver of type $A^{\infty}_{\infty}$ (\textit{respectively}, $A_\infty$) with arbitrary orientation without infinite directed paths, and the corresponding categories are denoted by $\repAdinfany$ (\textit{respectively}, $\repAsinfany$).

 \begin{proof}[Proof of Theorem \ref{thmB}]
 
 	By Prop.\ref{deqsinf} and Prop.\ref{deqdinf}, the proof of the theorem reduces to proving the derived equivalence between $\cohP$ and $\repAdinfany$, and between $\modZokx$ and $\repAsinfany$. 

    Firstly, we consider the case of \(A_{\infty}^{\infty}\). Let \(Q\) be an oriented quiver of type \(A_\infty^\infty\) without infinite directed paths, with vertex set \(\mathbb Z\). For each \(n\in\mathbb Z\), we define nonnegative integers \(a_n\) and \(b_n\) as follows.

\begin{itemize}
\item[-] If \(n=0\), we set
\[
a_0 = b_0 = 0.
\]
\item[-] If \(n>0\), then
\[
a_n = \#\bigl\{ i\in\mathbb Z \mid 0\le i<n \text{ and } i\to i+1 \text{ is an arrow in } Q \bigr\},
\]
\[
b_n = \#\bigl\{ i\in\mathbb Z \mid 0\le i<n \text{ and } i+1\to i \text{ is an arrow in } Q \bigr\}.
\]

\item[-] If \(n<0\), then
\[
a_n = \#\bigl\{ i\in\mathbb Z \mid n\le i<0 \text{ and } i\to i+1 \text{ is an arrow in } Q \bigr\},
\]
\[
b_n = \#\bigl\{ i\in\mathbb Z \mid n\le i<0 \text{ and } i+1\to i \text{ is an arrow in } Q \bigr\}.
\]
\end{itemize}
For each $n\in\mathbb Z$, define a line bundle
\[
L_n :=
\begin{cases}
\mathcal O(a_n\varepsilon_1-b_n\varepsilon_2), & n>0,\\[2mm]
\mathcal O, & n=0,\\[2mm]
\mathcal O(-a_n\varepsilon_1+b_n\varepsilon_2), & n<0.
\end{cases}
\]
We set
\[
\mathcal T_Q := \{ L_n \mid n\in\mathbb Z \}.
\]
     Then $\operatorname{add}\mathcal{T}_Q$ is equivalent to $\operatorname{proj} \mathbf{k}Q^{\mathrm{op}}$.
     By similar arguments as in the proof of  Prop.\ref{deqsinf}, we obtain that
$\mathcal{T}_{Q}$ forms a tilting class in $\cohP$, which yields a derived equivalence between $\cohP$ and $\repAdinfany$.

     To prove the derived equivalence between \(\modZokx\) and \(\repAsinfany\), we proceed analogously. Let \(Q'\) be an oriented quiver of type \(A_\infty\) without infinite directed paths, with vertex set \(\mathbb N^+\). For each \(m\in\mathbb N^+\), we define an integer \(i_m\in\mathbb N\) recursively as follows: set \(i_1:=0\); for \(m>1\), put
\[
i_m :=
\begin{cases}
i_{m-1}+1, & \text{if } m-1\to m \text{ is an arrow in } Q',\\[2mm]
i_{m-1},   & \text{if } m\to m-1 \text{ is an arrow in } Q'.
\end{cases}
\]
 Indeed, \(i_m\) is the number of forward arrows among the first \(m-1\) edges. For each \(m\in\mathbb N^+\), define an object
\[
S_{(m)} := S_{i_m}^{(m)}.
\]
In particular, $S_{(1)}=S_{0}$. We set
\[
\mathcal T_{Q'} := \{\, S_{(m)} \mid m\in\mathbb N^+ \,\}.
\]
Then \(\operatorname{add}\mathcal T_{Q'}\) is equivalent to \(\operatorname{proj} \mathbf{k} Q'^{\mathrm{op}}\). By the same arguments as in the proof of Proposition~\ref{deqsinf}, \(\mathcal T_{Q'}\) forms a tilting class in \(\modZokx\), and hence yields a derived equivalence between \(\modZokx\) and \(\repAsinfany\).
     
\end{proof}

\begin{remark}\label{rmk:hom-support-Q}
The tilting classes $\mathcal T_Q$ and $\mathcal T_{Q'}$
constructed in the above proof are two-sided
hom-support finite. 
\end{remark}
 
 \section{Isomorphism between $\cu_{\sqq}(\mathfrak{sl}_{\infty})$ and $\cu_{\sqq}(\mathfrak{sl}_{+\infty})$}\label{sect_5}
 
 In this section, we investigate the structure of the quantum groups $\cu_{v}(\mathfrak{sl}_{\infty})$ and $\cu_{v}(\mathfrak{sl}_{+\infty})$, and then give the proofs of Theorems \ref{thmA}, \ref{thmC}, and \ref{thmD}. Throughout this section, let $\bfk=\F_q$ be a finite field with $q$ elements.

 \subsection{PBW bases of $\cu_{v}(\mathfrak{sl}_{\infty})$ and $\cu_{v}(\mathfrak{sl}_{+\infty})$}
 In \cite[Thm 1.8]{Levendorsky:1991eh}, a concrete PBW basis of $\cu_{v}(\mathfrak{sl}_{\infty})$ is given, which is essentially similar to that for $\cu_{v}(\mathfrak{sl}_{n})$ in \cite{rosso1989analogue}. In this section, we present another PBW basis under a different ordering. 

 For $A, B  \in\cu_{v}(\mathfrak{sl}_{\infty}) $, we denote the commutator $[A, B] = AB - BA$ and the $a$-commutator $[A,B]_{a} = AB - aBA$ for $a \in \mathbb{Q}(v)$. 
 
 	Let \(\Delta^+_\infty\) be the set of positive roots of \(\mathfrak{sl}_\infty\), with simple roots \(\{\alpha_i\}_{i\in\mathbb Z}\). For each \(i\in\mathbb Z\), let \(E_i:=E_{\alpha_i}\) denote the corresponding Chevalley generator in \(\mathcal{U}_{v}(\mathfrak{sl}_{\infty})\).
 	
 	For any positive root \(\alpha_{i,j} \in \Delta^+_\infty\), where $i,\,j \in \mathbb{Z}$ and $i\le j$, there exists a unique sequence of successive simple roots of the form \(\{\alpha_i, \alpha_{i+1}, \dots, \alpha_{j}\}\) such that \(\alpha_{i,j} = \alpha_i + \alpha_{i+1} + \cdots + \alpha_{j}\). We define the \emph{root vector} \(E_{\alpha_{i,j}}\) associated to \(\alpha_{i,j}\) recursively:
 	\[
 	E_{\alpha_{i,j}} = [\cdots[[E_{i},E_{i+1}]_{v},E_{i+2}]_{v},\cdots,E_{j}]_{v}.
 	\]
 	The root vectors \(F_{-\alpha_{i,j}}\) for negative roots are defined analogously from the generators \(F_i:=F_{-\alpha_{i}}\):
    \[
 	F_{-\alpha_{i,j}} = [\cdots[[F_{i},F_{i+1}]_{v},F_{i+2}]_{v},\cdots,F_{j}]_{v}.
 	\]
    
     Define a total ordering on the set of positive roots \(\Delta^+_\infty\) as follows: for \(\alpha_{i,j}=\alpha_i+\cdots+\alpha_j\) and \(\alpha_{k,l}=\alpha_k+\cdots+\alpha_l\), we set
\[
\alpha_{i,j} \prec \alpha_{k,l}
\quad\text{if and only if}\quad
(j, \operatorname{ht}(\alpha_{i,j})) <_{\mathrm{lex}} (l, \operatorname{ht}(\alpha_{k,l})),
\]
where \(\operatorname{ht}(\alpha_{i,j})=j-i+1\). Note that our ordering on positive roots is by the right endpoint \(j\) (ascending) and then the height (equivalently, the left endpoint descending), whereas the ordering in \cite{Levendorsky:1991eh} is by the left endpoint \(i\) (descending) and then the right endpoint \(j\) (descending).

 Let \(\mathbf{B}^+\) be the set of all \emph{finite} monomials of the form
\[
\mathbf{E}_{\mathbf{m}} =
\prod_{\substack{\alpha\in\Delta_{\infty}^+ }}
E_{\alpha}^{m_{\alpha}},
\]
where:
\begin{itemize}
\item[(i)] the product is taken over all positive roots in increasing order \(\prec\);
\item[(ii)] \(\mathbf{m}=(m_\alpha)_{\alpha\in\Delta_\infty^+}\) is a finitely supported sequence of non-negative integers.
\end{itemize}
Dually, define \(\mathbf{B}^-\) for the negative part using the root vectors \(F_{-\alpha}\), and let \(\mathbf{B}^0\) be the set of all finite monomials in the commuting generators \(K_i^{\pm 1}\) (\(i\in\mathbb{Z}\)).

 We present a new PBW basis for $\cu_{v}(\mathfrak{sl}_{\infty})$, which is  similar to \cite[Thm 1.8]{Levendorsky:1991eh},
 but with a different ordering. 
 \begin{proposition}\label{base:Uqsl} The set
 	\[
 	\mathbf{B}_{\text{root}} = \left\{   \mathbf{F}_{\mathbf{n}} \cdot \mathbf{K}_{\mathbf{c}} \cdot\mathbf{E}_{\mathbf{m}} \mid \mathbf{F}_{\mathbf{n}} \in \mathbf{B}^-,\ \mathbf{K}_{\mathbf{c}} \in \mathbf{B}^0,\ \mathbf{E}_{\mathbf{m}} \in \mathbf{B}^+ \right\}
 	\]
 	forms a $\Q(v)$-basis of \(\cu_{v}(\mathfrak{sl}_{\infty})\).
 \end{proposition}
 
 Now we present a PBW basis for $\cu_{v}(\mathfrak{sl}_{+\infty})$. The construction is analogous to that of  $\cu_{v}(\mathfrak{sl}_{\infty})$, except that the index set is changed from $\mathbb{Z}$ to $\N^+$. Let \(\Delta^+_{+\infty}\) be the set of positive roots of \(\mathfrak{sl}_{+\infty}\). The definitions of the root vectors $E_{\beta_{i,j}}$ and $F_{-\beta_{i,j}}$ associated to each $\beta_{i,j}\in\Delta_{+\infty}^+$, together with those of the finite monomials $\mathbf{E}^+_{\mathbf{m}}$, $\mathbf{F}^+_{\mathbf{n}}$, $\mathbf{K}^+_{\mathbf{c}}$, and their corresponding sets $\mathbf{b}^+$, $\mathbf{b}^-$, $\mathbf{b}^0$, are all parallel.
 
 Similarly to Prop.\ref{base:Uqsl}, we have the following result.
 \begin{proposition}\label{base:Uqsl+} The set
 	\[
 	\mathbf{b}_{\text{root}} = \left\{   \mathbf{F}^+_{\mathbf{n}} \cdot \mathbf{K}^+_{\mathbf{c}} \cdot
    \mathbf{E}^+_{\mathbf{m}} \mid \mathbf{F}^+_{\mathbf{n}} \in \mathbf{b}^-,\ \mathbf{K}^{+}_{\mathbf{c}} \in \mathbf{b}^0,\ \mathbf{E}^+_{\mathbf{m}} \in \mathbf{b}^+ \right\}
 	\]
 	forms a $\Q(v)$-basis of \(\cu_{v}(\mathfrak{sl}_{+\infty})\).
 \end{proposition}
 
 \subsection{Proofs of Theorems \ref{thmC} and \ref{thmD}}

 We denote by $ \mathcal{U}_\sqq(\mathfrak{sl}_\infty)$ (\textit{respectively}, $ \mathcal{U}_\sqq(\mathfrak{sl}_{+\infty})$) the specialization of $ \mathcal{U}_v(\mathfrak{sl}_\infty)$ (\textit{respectively}, $ \mathcal{U}_v(\mathfrak{sl}_{+\infty})$) to $\sqq=\sqrt{q}$. For each category $\mathcal A$ considered below, denote by
$\cs\cd\widetilde{\ch}_{red}(\mathcal A)^{+}$ and
$\cs\cd\widetilde{\ch}_{red}(\mathcal A)^{-}$
the subalgebras spanned over $\Q(\sqq)$ by the classes
$[C_X]$ and $[C_X^*]$, respectively, with $X\in\mathcal A$.
We identify the classes of simple objects with the
corresponding simple roots and write
$\underline{\dim}X$ for the resulting dimension vector.
In particular,
\[
\underline{\dim}S_j^{(k)}=\alpha_{j-k+1,j},
\qquad
\underline{\dim}A_{i,j}=\beta_{i,j}
\quad\text{for }A_{i,j}\in\repAsinf.
\]
The positive and negative parts are graded by
$\deg[C_X]=\underline{\dim}X$ and
$\deg[C_X^*]=-\underline{\dim}X$, respectively.
 
 Let $\cs\cd\widetilde{\ch}_{red}(\modZokx)$ be the reduced twisted semi-derived Ringel--Hall algebra of the category $\modZokx$. 
 
 The verification of the generating relations in the theorem can be carried out in the setting of $\cu_\sqq(\mathfrak{sl}_{n})$, as established in \cite{xiao1997drinfeld}. However, a detailed proof is provided below.
 
 First, it is known that the Grothendieck group $\mathrm{K}_{0}(\modZokx)$ of $\modZokx$ satisfies\[\mathrm{K}_{0}(\modZokx)\cong \bigoplus_{i\in\mathbb{Z} } \mathbb{Z}[S_{i}].\]
 \begin{lemma}\label{lem_5.2}
 	In the twisted Hall algebra $\widetilde{\ch}(\modZokx)$, for $i,j\in\mathbb{Z}$, $k_{1},k_{2}\in \mathbb\N^+$ and $ 1<k \in \N^+$, one has the following relations:
 	\begin{itemize}
 		\item [(1)] $[S_{i}^{(k_{1})}]*[S_{j}^{(k_{2})}]\\=\begin{cases}
 			\sqq^{-1}([S_{i}^{(k_{1})}\oplus S_{j}^{(k_{2})}]+(q-1)[S_{i}^{(k_{2}-j+i)} \oplus S_{j}^{(k_{1}-i+j)}]) & \text{if }j<i \text{ and } k_{1}-k_{2}<i-j\le k_{1};\\
 			\sqq^{-1}([S_{i}^{(k_{1})}\oplus S_{j}^{(k_{2})}]) &\text{if }i\le j \text{ and } k_2-k_1\le j-i <k_2; \\
            [S_{i}^{(k_1)}\oplus S_{j}^{(k_2)}] &\text{otherwise.}
 		\end{cases}$

 		\item [(2)] $\big[[S_{i-k+1}],[S_i^{(k-1)}]\big]_{\sqq}=(1-q)[S_{i}^{(k)}].$
 	\end{itemize}
 \end{lemma}
 \begin{proof}
 	The result follows from Prop.\ref{SS}.
 \end{proof}
 
It is straightforward to check that these relations still hold after replacing \( [S_{i}^{(k)}] \) with \( [C_{S_{i}^{(k)}}] \) or \( [C_{S_{i}^{(k)}}^*] \) in \( \cs\cd\widetilde{\ch}_{red}(\modZokx) \) (for all \( i\in\mathbb Z,\ k\in\mathbb N^+ \)). The following lemma verifies the Serre relations
\textup{(6)}--\textup{(7)} in Def.~\ref{Uqrelation} for
$[C_{S_i}]$. The corresponding relations for $[C_{S_i}^*]$
are proved similarly and are therefore omitted.
 
 \begin{lemma}\label{Serre:S}
 	For $i,\, j\in \mathbb{Z}$ with $|i-j|=1$, one has
 	\[[C_{S_{i}}]^{*2}*[C_{S_{j}}]-(\sqq+\sqq^{-1})[C_{S_{i}}]*[C_{S_{j}}]*[C_{S_{i}}]+[C_{S_{j}}]*[C_{S_{i}}]^{*2}=0\]
 \end{lemma}
 
 \begin{proof}
 	Without loss of generality, we may assume that $i=0$ and $j=1$.
 	
     For the first term one has $[C_{S_{0}}]*[C_{S_{0}}]*[C_{S_{1}}]=\sqq^{-1}[C_{S_{0}}\oplus C_{S_{0}}\oplus C_{S_{1}}]$.
     
 	For the middle term:
 		$$\begin{aligned}
 			&[C_{S_{0}}]*[C_{S_{1}}]*[C_{S_{0}}]\\&=[C_{S_{0}}\oplus C_{S_{1}}]*[C_{S_{0}}]\\
 			&=\dfrac{|\Ext^1(C_{S_{0}}\oplus C_{S_{1}},C_{S_{0}})_{C_{S_{0}}\oplus C_{S_{1}}\oplus C_{S_{0}}}|}{|\Hom(C_{S_{0}}\oplus C_{S_{1}},C_{S_{0}})|}[C_{S_{0}}\oplus C_{S_{1}}\oplus C_{S_{0}}]\\
 			&\qquad\qquad +\dfrac{|\Ext^1(C_{S_{0}}\oplus C_{S_{1}},C_{S_{0}})_{C_{S_{0}}\oplus C_{S_{1}^{(2)}}}|}{|\Hom(C_{S_{0}}\oplus C_{S_{1}},C_{S_{0}})|}[C_{S_{1}^{(2)}}\oplus C_{S_{0}}]\\
 			&=\dfrac{1}{q}[C_{S_{0}}\oplus C_{S_{1}}\oplus C_{S_{0}}]+ \dfrac{(q-1)}{q}[C_{S_{1}^{(2)}}\oplus C_{S_{0}}].
 		\end{aligned}$$
        
 		For the last term:\\
 		$$\begin{aligned}
 			&[C_{S_{1}}]*[C_{S_{0}}]*[C_{S_{0}}]\\
 			&=\sqq^{-1}([C_{S_{1}}\oplus C_{S_{0}}]+(q-1)[C_{S_{1}^{(2)}}])*[C_{S_{0}}]\\
 			&= \sqq^{-1}([C_{S_{1}}\oplus C_{S_{0}}]*[C_{S_{0}}]+(q-1)[C_{S_{1}^{(2)}}]*[C_{S_{0}}])\\
 			&=\sqq^{-1}([C_{S_{1}}\oplus C_{S_{0}}]*[C_{S_{0}}])+(\sqq-\sqq^{-1})[C_{S_{1}^{(2)}}\oplus C_{S_{0}}].
 		\end{aligned}
 		$$
 	
 	Finally, summing up yields the desired equality.
 \end{proof}
 \begin{proof}[Proof of Theorem \ref{thmC}]
 	The algebra homomorphism is demonstrated by verifying the generating relations defined by Def.\ref{Uqrelation}:
 	\begin{itemize}[align=left]
 		\item [(1)] $K_{i}K_{j}=K_{j}K_{i}$, $K_{i}K_{i}^{-1}=1$. This is immediate.
 		\item [(2)] $K_{i}E_{j}=\sqq^{a_{ij}}E_{j}K_{i}$. It follows from Lemma \ref{lem:KC}.
 		\item [(3)] $K_{i}F_{j}=\sqq^{-a_{ij}}F_{j}K_{i}$. Similarly to (2).
 		\item [(4)] $E_{i}E_{j}=E_{j}E_{i}$, $F_{i}F_{j}=F_{j}F_{i}$ when $|i-j|>1$. It follows from Lemma \ref{lem_5.2}. For the case of $k_{1}=1=k_{2}$ and $|i-j|>1$, one has $[C_{S_{i}}]*[C_{S_{j}}]=[C_{S_{i}}\oplus C_{S_{j}}]=[C_{S_{j}}]*[C_{S_{i}}]$.
 		\item [(5)] \( E_i F_j - F_j E_i = \delta_{i,j} \dfrac{{K}_i -K_i^{-1}}{\sqq - \sqq^{-1}} \). First by Lemma \ref{lem:CC*}, for the case of $i=j$:
 		$$\begin{aligned}
 			[C_{S_{i}}]*[C_{S_{i}}^*]=[C_{S_{i}}\oplus C_{S_{i}}^*]+(q-1)[K_{S_{i}}^*],\\
 			[C_{S_{i}}^*]*[C_{S_{i}}]=[C_{S_{i}}\oplus C_{S_{i}}^*]+(q-1)[K_{S_{i}}].
 		\end{aligned}
 		$$
 		Then one has 
 		$$  (\frac{-1}{q-1}\cdot\frac{1}{\sqq-\sqq^{-1}})([C_{S_{i}}]*[C_{S_{i}}^*]-[C_{S_{i}}^*]*[C_{S_{i}}])=\dfrac{{[K_{S_i}]} -[K_{S_i}^*]}{\sqq - \sqq^{-1}}. $$
 		For the case of $i\neq j$, $[C_{S_{i}}]*[C_{S_{j}}^*]=[C_{S_{i}}\oplus C_{S_{j}}^*]=[C_{S_{j}}^*]*[C_{S_{i}}]$, since $\Hom(S_{i},S_{j})=0$ for $i\neq j$.
 		\item [(6),(7)] These follow immediately from Lem.\ref{Serre:S}.
 	\end{itemize} 
    
    By Lem.\ref{lem_5.2}, and by induction, we arrive at the following decomposition formula:
    \[
     \begin{aligned}
      [C_{S_{j}^{(k)}}]&=\frac{1}{1-q}\big[[C_{S_{j-k+1}}],[C_{S_{j}^{(k-1)}}]\big]_{\sqq}\\
      &=\frac{1}{(1-q)^2}\big[[C_{S_{j-k+1}}],\big[[C_{S_{j-k+2}}],[C_{S_{j}^{(k-2)}}]\big]_{\sqq}\big]_{\sqq}\\
      & =\frac{1}{(1-q)^{k-1}} 
     \big[[C_{S_{j-k+1}}],\big[[C_{S_{j-k+2}}],\big[\cdots,\big[[C_{S_{j-1}}],[C_{S_{j}}]\big]_{\sqq}\cdots\big]_{\sqq}\big]_{\sqq}\big]_{\sqq}.
   \end{aligned}
    \]
    
   In the notation of Prop.\ref{base:Uqsl}, let
$\mathbf m=(m_\alpha)_{\alpha\in\Delta_\infty^+}$
be a finitely supported family of nonnegative integers.
Write
\[
\mathbf E_{\mathbf m}
=
\prod_{t=1}^{r}
E_{\alpha_{i_t,j_t}}^{m_{\alpha_{i_t,j_t}}},
\qquad
\alpha_{i_1,j_1}\prec\cdots\prec\alpha_{i_r,j_r},
\]
where the listed roots are those in the support of
$\mathbf m$.
Set $k_t=j_t-i_t+1$ and define
\[
X_{\mathbf m}
:=
\bigoplus_{t=1}^{r}
\left(S_{j_t}^{(k_t)}\right)^{\oplus m_{\alpha_{i_t,j_t}}},
\qquad
\mathbf C_{\mathbf m}
:=
\prod_{t=1}^{r}
\left[
C_{\left(S_{j_t}^{(k_t)}\right)^{\oplus
m_{\alpha_{i_t,j_t}}}}
\right].
\]

By the definition of $\prec$, the pairs $(j_t,k_t)$
are in increasing lexicographic order.
Prop.\ref{SS} therefore gives
\[
\operatorname{Ext}^1
\left(S_{j_s}^{(k_s)},S_{j_t}^{(k_t)}\right)=0
\qquad((j_s,k_s)<_{\operatorname{lex}}(j_t,k_t)).
\]
Thus only split extensions occur in the ordered product,
and
\[
\mathbf C_{\mathbf m}
=
a_{\mathbf m}[C_{X_{\mathbf m}}],
\qquad
a_{\mathbf m}\in\Q(\sqq)^\times.
\]
By the classification of indecomposable objects and the
Krull--Schmidt theorem, the objects $X_{\mathbf m}$
run through all isomorphism classes in $\modZokx$.
Consequently, the $\mathbf C_{\mathbf m}$ form a basis of
$\cs\cd\widetilde{\ch}_{red}(\modZokx)^{+}$.

The preceding recursive formula, together with the
definition of $\Phi_1$, shows that
$\Phi_1(E_{\alpha_{j-k+1,j}})$ is a nonzero scalar
multiple of $[C_{S_j^{(k)}}]$.
Here the left-nested and right-nested commutators agree,
since generators with nonadjacent indices commute.
Moreover,
$\operatorname{Ext}^1(S_j^{(k)},S_j^{(k)})=0$,
so every power $[C_{S_j^{(k)}}]^{*m}$ is a nonzero
scalar multiple of $[C_{(S_j^{(k)})^{\oplus m}}]$.
It follows that
\[
\Phi_1(\mathbf E_{\mathbf m})
=
b_{\mathbf m}\mathbf C_{\mathbf m},
\qquad
b_{\mathbf m}\in\Q(\sqq)^\times.
\]
Since the $\mathbf E_{\mathbf m}$ form a PBW basis,
the restriction
\[
\Phi_1^+:
\cu_{\sqq}^{+}(\mathfrak{sl}_{\infty})
\longrightarrow
\cs\cd\widetilde{\ch}_{red}(\modZokx)^{+}
\]
is an isomorphism.

Similarly, defining $\mathbf C_{\mathbf n}^{*}$ using
the classes $[C_X^*]$, we obtain a basis of
$\cs\cd\widetilde{\ch}_{red}(\modZokx)^{-}$ and
\[
\Phi_1(\mathbf F_{\mathbf n})
=
b'_{\mathbf n}\mathbf C_{\mathbf n}^{*},
\qquad
b'_{\mathbf n}\in\Q(\sqq)^\times.
\]
Hence the restriction of $\Phi_1$ to the negative part
is also an isomorphism.
On the torus part, the assignments
\[
\mathbf K_{\mathbf c}
=
\prod_{i\in\mathbb Z}K_i^{c_i}
\longmapsto
K_{\sum_{i\in\mathbb Z}c_i\widehat{S_i}}
\]
give an isomorphism, since the classes $\widehat{S_i}$
form a basis of $K_0(\modZokx)$.
The triangular decompositions of the two algebras
therefore imply that $\Phi_1$ is an isomorphism.

 \end{proof}

  Recall from Lem.\ref{extA} that the simple representation $A_{i,i}$ in $\repAsinf$ $(i\in \mathbb\N^+)$ is projective for odd $i$ and injective for even $i$.
 
 \begin{lemma}\label{A[]}
   For $i,j\in\N^+$, one has
 	\begin{itemize}
 		\item [(1)] For $i$ odd and $i< j$, $\big[[C_{A_{i,i}}],[C_{A_{i+1,j}}]\big]_{\sqq}=(1-q)[C_{A_{i,j}}]$.
 		\item [(2)] For $i$ even and $i< j$, $\big[[C_{A_{i,i}}],[C_{A_{i+1,j}}]\big]_{\sqq^{-1}}=(\sqq-\sqq^{-1})[C_{A_{i,j}}]$.
 	\end{itemize}
 \end{lemma}
 
 \begin{proof}
 	The result follows from Lem.\ref{extA}.
 \end{proof}

\begin{remark}\label{rmkCA}
    
 For \(r\in\mathbb N^+\), set
\[
\epsilon_r:=
\begin{cases}
\sqq,      & \text{if \(r\) is odd},\\
\sqq^{-1}, & \text{if \(r\) is even},
\end{cases}
\qquad
c_r:=
\begin{cases}
1-q,                  & \text{if \(r\) is odd},\\
\sqq-\sqq^{-1},          & \text{if \(r\) is even}.
\end{cases}
\]
Then Lem.\ref{A[]} can be written uniformly as
\[
[C_{A_{r,j}}]
=
c_r^{-1}
\big[[C_{A_{r,r}}],[C_{A_{r+1,j}}]\big]_{\epsilon_r},
\qquad r<j.
\]
Iterating this identity gives
\[
\begin{aligned}
[C_{A_{i,j}}]
={}&b_{i,j}
\bigg[
[C_{A_{i,i}}],
\bigg[
[C_{A_{i+1,i+1}}],
\ldots,
\big[[C_{A_{j-1,j-1}}],[C_{A_{j,j}}]\big]_{\epsilon_{j-1}}
\ldots
\bigg]_{\epsilon_{i+1}}
\bigg]_{\epsilon_i},
\\
b_{i,j}
:={}&\prod_{r=i}^{j-1}c_r^{-1}
\in\mathbb Q(\sqq)^\times.
\end{aligned}
\]
Using the identity
\[
[x,y]_{\sqq^{-1}}
=
[x,y]_{\sqq}
+
(\sqq-\sqq^{-1})\,y*x,\qquad \text{ for any }x,\,y\in \cs\cd\widetilde{\ch}_{red}(\repAsinf)
\]
repeatedly, we obtain
\[
[C_{A_{i,j}}]
=b_{i,j}
\bigg[
[C_{A_{i,i}}],
\bigg[
[C_{A_{i+1,i+1}}],
\ldots,
\big[[C_{A_{j-1,j-1}}],[C_{A_{j,j}}]\big]_{\sqq}
\ldots
\bigg]_{\sqq}
\bigg]_{\sqq}
+\sum_{[M]\in D_{i,j}}\lambda_M[C_M], 
\]
where \(\lambda_M\in\mathbb Q(\sqq)\), and \(D_{i,j}\)
denotes the set of isomorphism classes of decomposable
representations with the same dimension vector as
\(A_{i,j}\). Indeed, for every even $l$ with $i\le l<j$ and every
representation $Y$ with
$\underline{\dim}Y=\underline{\dim}A_{l+1,j}$, one has
\[
\operatorname{Hom}(Y,A_{l,l})
=
\operatorname{Ext}^{1}(Y,A_{l,l})=0,
\]
and hence
\[
[C_Y]*[C_{A_{l,l}}]=[C_{Y\oplus A_{l,l}}].
\]
The arrow between $l$ and $l+1$ is therefore zero and
remains zero under subsequent Hall multiplications by
the remaining simple objects. Since the resulting
representations have nonzero support on both sides
of this arrow, they are decomposable.
\end{remark}

\begin{proof}[Proof of Theorem \ref{thmD}]
  We only verify the one-to-one correspondence between their bases, since the verification of generating relations is similar to the proof of Theorem \ref{thmC}. First, we present the following diagram:
 
  
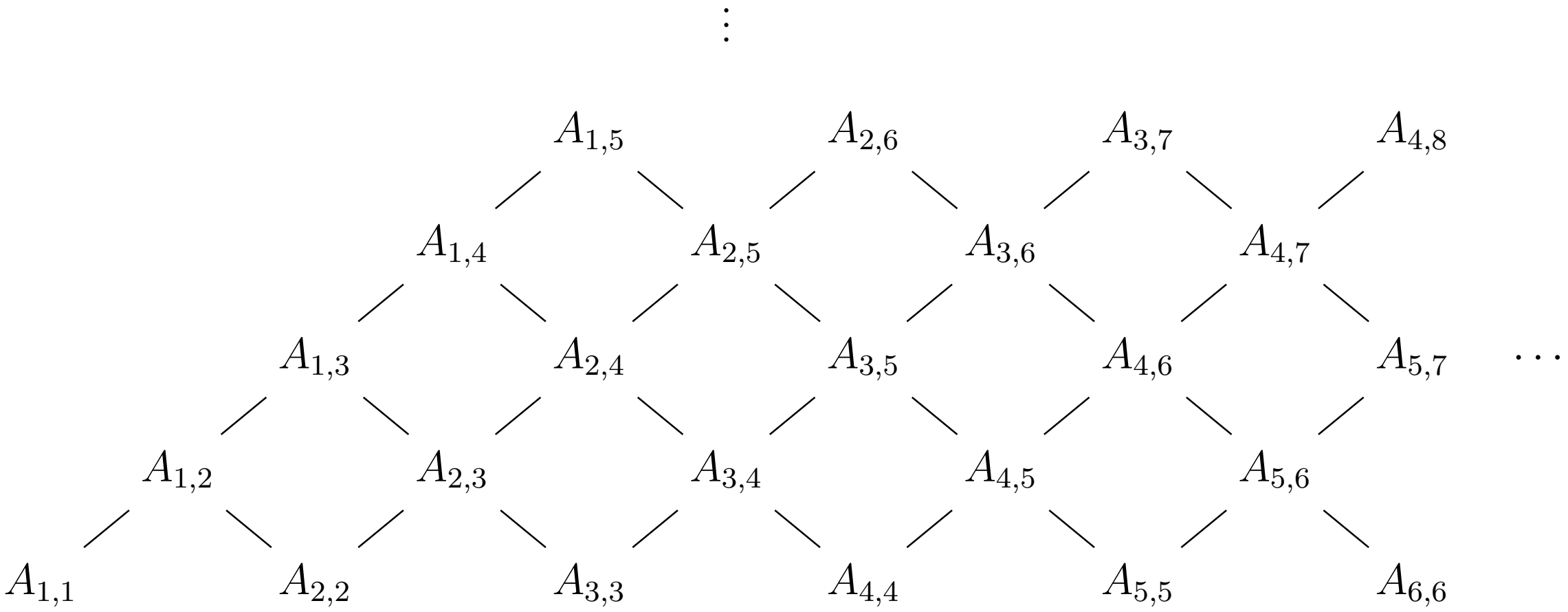
\[\begin{tikzcd}[column sep=tiny,row sep=small]
 	&&&&& \vdots \\
 	&&&& {A_{1,5}} && {A_{2,6}} && {A_{3,7}} && {A_{4,8}} \\
 	&&& {A_{1,4}} && {A_{2,5}} && {A_{3,6}} && {A_{4,7}} \\
 	&& {A_{1,3}} && {A_{2,4}} && {A_{3,5}} && {A_{4,6}} && {A_{5,7}} & \cdots \\
 	& {A_{1,2}} && {A_{2,3}} && {A_{3,4}} && {A_{4,5}} && {A_{5,6}} \\
 	{A_{1,1}} && {A_{2,2}} && {A_{3,3}} && {A_{4,4}} && {A_{5,5}} && {A_{6,6}}
 	\arrow[no head, from=2-5, to=3-6]
 	\arrow[no head, from=2-7, to=3-8]
 	\arrow[no head, from=2-9, to=3-10]
 	\arrow[no head, from=3-4, to=2-5]
 	\arrow[no head, from=3-4, to=4-5]
 	\arrow[no head, from=3-6, to=2-7]
 	\arrow[no head, from=3-6, to=4-7]
 	\arrow[no head, from=3-8, to=2-9]
 	\arrow[no head, from=3-8, to=4-9]
 	\arrow[no head, from=3-10, to=2-11]
 	\arrow[no head, from=3-10, to=4-11]
 	\arrow[no head, from=4-3, to=3-4]
 	\arrow[no head, from=4-3, to=5-4]
 	\arrow[no head, from=4-5, to=3-6]
 	\arrow[no head, from=4-5, to=5-6]
 	\arrow[no head, from=4-7, to=3-8]
 	\arrow[no head, from=4-7, to=5-8]
 	\arrow[no head, from=4-9, to=3-10]
 	\arrow[no head, from=4-9, to=5-10]
 	\arrow[no head, from=5-2, to=4-3]
 	\arrow[no head, from=5-2, to=6-3]
 	\arrow[no head, from=5-4, to=4-5]
 	\arrow[no head, from=5-4, to=6-5]
 	\arrow[no head, from=5-6, to=4-7]
 	\arrow[no head, from=5-6, to=6-7]
 	\arrow[no head, from=5-8, to=4-9]
 	\arrow[no head, from=5-8, to=6-9]
 	\arrow[no head, from=5-10, to=4-11]
 	\arrow[no head, from=5-10, to=6-11]
 	\arrow[no head, from=6-1, to=5-2]
 	\arrow[no head, from=6-3, to=5-4]
 	\arrow[no head, from=6-5, to=5-6]
 	\arrow[no head, from=6-7, to=5-8]
 	\arrow[no head, from=6-9, to=5-10]
 \end{tikzcd}\]
 In the bottom row of the above diagram, we place the simple objects \(A_{i,i}\) of \(\repAsinf\) according to increasing \(i \in \N^+\). The second row consists of extensions of neighboring objects from the first row, and the remaining rows are built recursively using the extension relations:
  
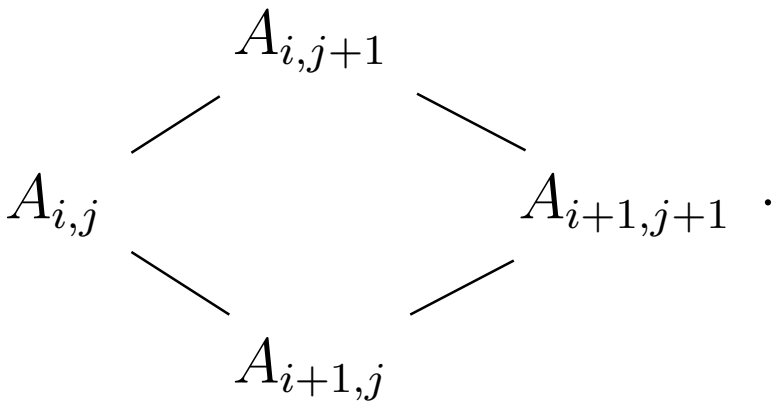
\[\begin{tikzcd}[sep=small]
	& {A_{i,j+1}} & \\
	{A_{i,j}} && {A_{i+1,j+1}} \\
	& {A_{i+1,j}}
	\arrow[no head, from=1-2, to=2-3]
	\arrow[no head, from=2-1, to=1-2]
	\arrow[no head, from=2-1, to=3-2]
	\arrow[no head, from=3-2, to=2-3]
\end{tikzcd}.\]
The diagram illustrates the correspondence between
indecomposable objects in $\repAsinf$ and positive roots
of $\mathfrak{sl}_{+\infty}$.
By Remark \ref{rmkCA}, we have
\[
[C_{A_{i,j}}]
=
b'_{i,j}\Phi_2(E_{\beta_{i,j}})
+\sum_{[M]\in D_{i,j}}b_M[C_M],
\qquad
b'_{i,j}\in\mathbb Q(\sqq)^\times.
\]
Moreover, the recursive formula in Remark \ref{rmkCA}
shows, by induction on $j-i$, that every $[C_{A_{i,j}}]$
belongs to
$\Phi_2(\cu_{\sqq}^{+}(\mathfrak{sl}_{+\infty}))$.
Since $\operatorname{Ext}^1(A_{i,j},A_{i,j})=0$,
the power $[C_{A_{i,j}}]^{*m}$ is a nonzero scalar
multiple of $[C_{A_{i,j}^{\oplus m}}]$.
Hence all ordered monomials
\[
P_{\mathbf m}
:=
\prod_{\beta_{i,j}}^{\prec}
[C_{A_{i,j}^{\oplus m_{\beta_{i,j}}}}]
\]
belong to the image of $\Phi_2$.
By the Hall--PBW basis property, these monomials form
a basis of
$\cs\cd\widetilde{\ch}_{red}(\repAsinf)^{+}$.
Therefore the restriction
\[
\Phi_2^{+}:
\cu_{\sqq}^{+}(\mathfrak{sl}_{+\infty})
\longrightarrow
\cs\cd\widetilde{\ch}_{red}(\repAsinf)^{+}
\]
is surjective. 
The two PBW bases are indexed by the same finitely
supported families
$\mathbf m=(m_{\beta_{i,j}})$:
\[
\mathbf E_{\mathbf m}^{+}
=
\prod_{\beta_{i,j}}^{\prec}
E_{\beta_{i,j}}^{m_{\beta_{i,j}}}
\quad\longleftrightarrow\quad
P_{\mathbf m}.
\]
Both monomials have degree
$\sum_{i\leq j}m_{\beta_{i,j}}\beta_{i,j}$.
For each fixed dimension vector $\mathbf d$, there
are only finitely many such families satisfying
\[
\sum_{i\leq j}m_{\beta_{i,j}}\beta_{i,j}=\mathbf d.
\]
Thus the corresponding homogeneous components have
the same finite dimension.
Since $\Phi_2^{+}$ preserves the grading, its
surjectivity implies that it is an isomorphism.

The same argument applies to the negative parts.
Moreover, the assignments
\[
\mathbf K_{\mathbf c}^{+}
=\prod_i K_i^{c_i}
\longmapsto
K_{\sum_i c_i\widehat{A_{i,i}}}
\]
give an isomorphism of the torus parts, since the
classes $\widehat{A_{i,i}}$ form a basis of
$K_0(\repAsinf)$.
The triangular decompositions of the two algebras
therefore imply that $\Phi_2$ is an isomorphism.

The following diagram illustrates the analogous
correspondence for $\repAdinf$.
Replacing the index set $\mathbb N^+$ by $\mathbb Z$,
the same argument proves that
\[
\Phi_3:
\cu_{\sqq}(\mathfrak{sl}_{\infty})
\longrightarrow
\cs\cd\widetilde{\ch}_{red}(\repAdinf)
\]
is an isomorphism.
Indeed, every dimension vector still has finite
support, so the homogeneous components of the
positive and negative parts remain finite-dimensional.

 
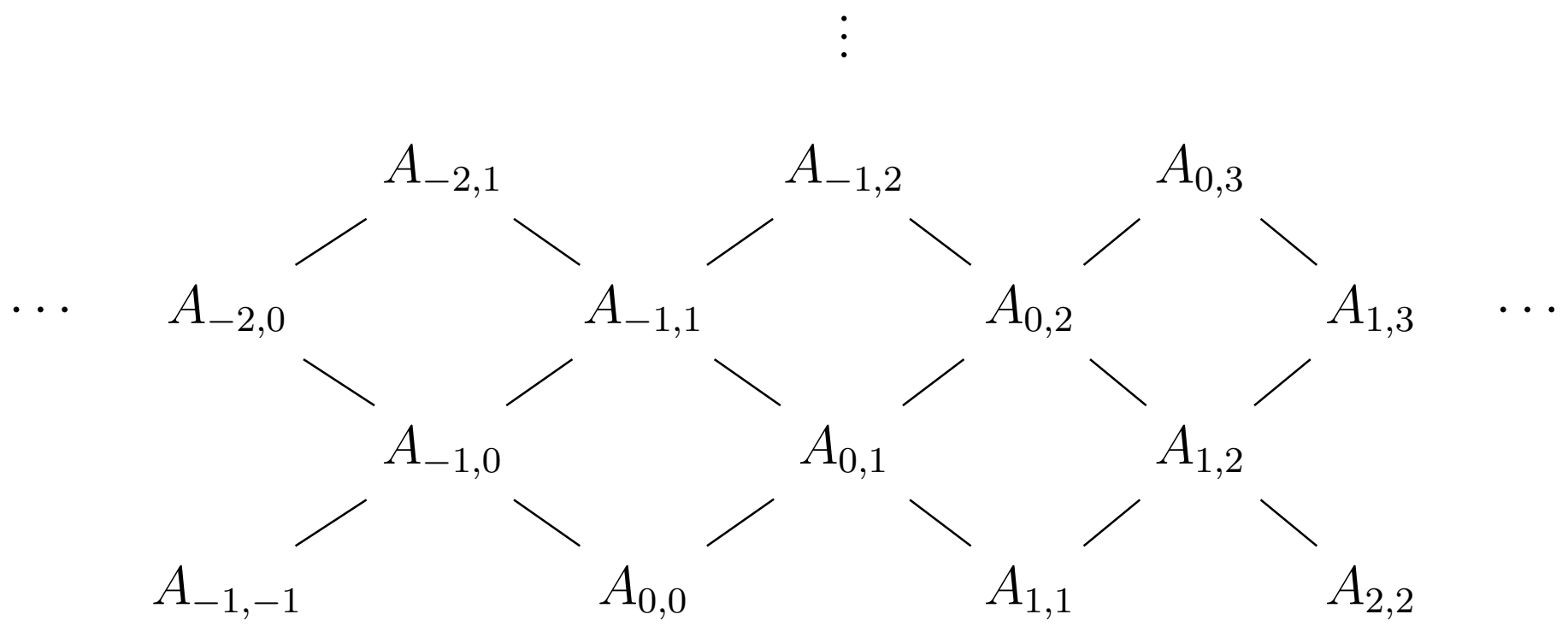
\[\begin{tikzcd}[column sep=tiny,row sep=small]
 	&&&& \vdots \\
 	&& {A_{-2,1}} && {A_{-1,2}} && {A_{0,3}} \\
 	\cdots & {A_{-2,0}} && {A_{-1,1}} && {A_{0,2}} && {A_{1,3}} & \cdots \\
 	&& {A_{-1,0}} && {A_{0,1}} && {A_{1,2}} \\
 	& {A_{-1,-1}} && {A_{0,0}} && {A_{1,1}} && {A_{2,2}}
 	\arrow[no head, from=2-3, to=3-4]
 	\arrow[no head, from=2-5, to=3-6]
 	\arrow[no head, from=2-7, to=3-8]
 	\arrow[no head, from=3-2, to=2-3]
 	\arrow[no head, from=3-4, to=2-5]
 	\arrow[no head, from=3-4, to=4-3]
 	\arrow[no head, from=3-6, to=2-7]
 	\arrow[no head, from=3-6, to=4-5]
 	\arrow[no head, from=4-3, to=3-2]
 	\arrow[no head, from=4-3, to=5-4]
 	\arrow[no head, from=4-5, to=3-4]
 	\arrow[no head, from=4-5, to=5-6]
 	\arrow[no head, from=4-7, to=3-6]
 	\arrow[no head, from=4-7, to=3-8]
 	\arrow[no head, from=4-7, to=5-8]
 	\arrow[no head, from=5-2, to=4-3]
 	\arrow[no head, from=5-4, to=4-5]
 	\arrow[no head, from=5-6, to=4-7]
 \end{tikzcd}\]

\end{proof}

 \subsection{Proof of Theorem \ref{thmA}}

The following lemma is a generalization of the conclusion in Section 5 of \cite{lu2021semi} to the tilting class version.
 \begin{lemma}\label{leminvariant}
 	Let $\mathcal A$ and $\mathcal B$ be finitary hereditary
    $\mathbf k$-linear abelian categories. Assume that $\mathcal{A}$ satisfies Serre duality. If $\ca$ and $\cb$ are derived equivalent via a two-sided hom-support finite tilting class $\Theta$, then there exists an isomorphism between the semi-derived Hall algebras $\cs\cd\ch(\ca)$ and $\cs\cd\ch(\cb)$. In particular, there also exists an isomorphism between the reduced twisted semi-derived Hall algebras $\cs\cd\widetilde{\ch}_{red}(\ca)$ and $\cs\cd\widetilde{\ch}_{red}(\cb)$.
 \end{lemma}
 
\begin{remark}
The proof follows the argument in \cite[Sect.~5]{lu2021semi}.
Put
$\mathcal T=\operatorname{Fac}\Theta
=\ker\operatorname{Ext}^{1}_{\mathcal A}(\Theta,-)$.
In the present setting, Serre duality and the two-sided
hom-support finiteness of $\Theta$ imply that
$\operatorname{Ext}^{1}_{\mathcal A}(\Theta,A)$ has finite support
for every $A\in\mathcal A$.
Finite universal extensions therefore show that
$\mathcal T$ cogenerates $\mathcal A$.

Lem.~\ref{lem:hom-support} ensures that $\add\Theta$ is
functorially finite, while Lem.~\ref{lemTilting} identifies
$\add\Theta$ with the Ext-projective objects of $\mathcal T$.
Thus the constructions in \cite[Props.~5.5--5.8]{lu2021semi}
yield the corresponding finite $\Theta$-resolutions.
The localization argument in
\cite[Thm.~5.13 and Cor.~5.14]{lu2021semi}
then applies with $\add T$ replaced by $\add\Theta$.
Using $\add\Theta\simeq\operatorname{proj}\mathcal B$,
we obtain the required isomorphism, which is also compatible
with the Euler twisting and the reduction.
\end{remark}

 Combining Theorems \ref{thmC} and \ref{thmD}, and Lem.\ref{leminvariant}, we have thus established the following propositions:
 
 \begin{proposition}
 	The derived equivalence $\repAsinf\simeq\modZokx$ induces the following isomorphisms of algebras:
 	\[\begin{tikzcd}
 		{\mathcal{U}_{\sqq}(\mathfrak{sl}_{\infty})} &&& {\mathcal{S}\mathcal{D}\widetilde{\mathcal{H}}_{red}(\modZokx)} \\
 		\\
 		{\mathcal{U}_{\sqq}(\mathfrak{sl}_{+\infty})} &&& {\cs\cd\widetilde{\ch}_{red}(\repAsinf).}
 		\arrow["\Phi_{1}", from=1-1, to=1-4]
 		\arrow["\cong"', dashed, from=1-1, to=3-1]
 		\arrow["\cong", from=1-4, to=3-4]
 		\arrow["\Phi_{2}", from=3-1, to=3-4]
 	\end{tikzcd}\]
\end{proposition}
 
 \begin{proposition}

 	The derived equivalences $\cohP  \simeq \repAdinf \simeq \repAdinfany$ induce the following isomorphisms of algebras:
 	
 	\[\begin{tikzcd}
 		{\mathcal{U}_{\sqq}(\mathfrak{sl}_{\infty})} &&& {\mathcal{SD}\widetilde{\mathcal{H}}_{red}(\repAdinf)} \\
 		&&& {\cs\cd\widetilde{\ch}_{red}(\cohP)} \\
 		&&& {\cs\cd\widetilde{\ch}_{red}(\repAdinfany).}
 		\arrow["{\Phi_{3}}", from=1-1, to=1-4]
 		\arrow["\cong"', dashed, from=1-1, to=2-4]
 		\arrow["\cong"', dashed, from=1-1, to=3-4]
 		\arrow[""', from=1-4, to=2-4]
 		\arrow[""', from=2-4, to=3-4]
 	\end{tikzcd}\]
\end{proposition}

Together with Theorem \ref{thmB} and Lem.\ref{leminvariant}, these two propositions imply Theorem \ref{thmA}.

\subsection*{Acknowledgments}
This work is partially supported by
Fundamental Research Funds for Central Universities of China (No. 20720250059), Fujian Provincial Natural Science Foundation of China (No. 2024J010006) and
the National Natural Science Foundation of China (No. 12271448, 12471035).

  
\bibliographystyle{IEEEtran}

\begin{thebibliography}{99}

\bibitem{barnard2023cambrian}
E. Barnard, E. Gunawan, E. Meehan, and R. Schiffler,
Cambrian combinatorics on quiver representations (type A),
\emph{Advances in Applied Mathematics}, \textbf{143} (2023), 102428.

\bibitem{BautistaLiuPaquette2013representation}
R. Bautista, S. Liu, and C. Paquette,
Representation theory of strongly locally finite quivers,
\emph{Proceedings of the London Mathematical Society}, \textbf{106} (2013), 97--162.

\bibitem{Faisceaux}
A. Beilinson, J. Bernstein, P. Deligne, and O. Gabber,
Faisceaux pervers,
\emph{Ast\'erisque}, \textbf{100} (2018), vi+180.

\bibitem{burbanelliptic}
I. Burban and O. Schiffmann,
On the Hall algebra of an elliptic curve I,
\emph{Duke Mathematical Journal}, \textbf{161} (2012), 1171--1231.

\bibitem{burban2010composition}
I. Burban and O. Schiffmann,
The composition Hall algebra of a weighted projective line,
\emph{Journal f\"ur die reine und angewandte Mathematik}, \textbf{679} (2013), 75--124.

\bibitem{dou2012hall}
R. Dou, Y. Jiang, and J. Xiao,
The Hall algebra approach to Drinfeld's presentation of quantum loop algebras,
\emph{Advances in Mathematics}, \textbf{231} (2012), 2593--2625.

\bibitem{drinfeld1986quantum}
V. G. Drinfeld,
Quantum groups,
\emph{Zapiski Nauchnykh Seminarov LOMI}, \textbf{155} (1986), 18--49.

\bibitem{green1995hall}
J. A. Green,
Hall algebras, hereditary algebras and quantum groups,
\emph{Inventiones Mathematicae}, \textbf{120} (1995), 361--377.

\bibitem{HRS}
D. Happel, I. Reiten, and S. O. Smal\o,
Tilting in abelian categories and quasitilted algebras,
\emph{Memoirs of the American Mathematical Society}, \textbf{120} (1996), no. 575, viii+88.

\bibitem{JaworskaPastuszak}
A. Jaworska-Pastuszak, G. Pastuszak and G. Bobiński,
On Krull--Gabriel dimension of cluster repetitive categories and cluster-tilted algebras,
\emph{Journal of Pure and Applied Algebra}, \textbf{229} (2025), no.~1,
Paper No.~107823.

\bibitem{kac1990infinite}
V. G. Kac,
\emph{Infinite-dimensional Lie algebras},
Cambridge University Press, 1990.

\bibitem{lenzing2006hereditaryEuler}
H. Lenzing and I. Reiten,
Hereditary Noetherian categories of positive Euler characteristic,
\emph{Mathematische Zeitschrift}, \textbf{254} (2006), 133--171.

\bibitem{Levendorsky:1991eh}
S. Levendorski\u{i} and Y. Soibelman,
Quantum group $A_{\infty}$,
\emph{Communications in Mathematical Physics}, \textbf{140} (1991), 399--414.

\bibitem{lin2011representations}
Z. Lin, J. Xiao, and G. Zhang,
Representations of tame quivers and affine canonical bases,
\emph{Publications of the Research Institute for Mathematical Sciences}, \textbf{47} (2011), 825--885.

\bibitem{lu2021semi}
M. Lu and L. Peng,
Semi-derived Ringel-Hall algebras and Drinfeld double,
\emph{Advances in Mathematics}, \textbf{383} (2021), 107668.

\bibitem{lusztig2010introduction}
G. Lusztig,
\emph{Introduction to quantum groups},
Modern Birkh\"auser Classics, Birkh\"auser/Springer, New York, 2010 (Reprint of the 1994 edition).

\bibitem{mansuy2015extremal}
M. Mansuy,
Extremal Loop Weight Modules for $U_q(\hat{\mathfrak{sl}}_{\infty})$,
\emph{Algebras and Representation Theory}, \textbf{18} (2015), 1505--1532.

\bibitem{neeb2001classification}
K.-H. Neeb and N. Stumme,
On the classification of locally finite split simple Lie algebras,
\emph{Journal f\"ur die reine und angewandte Mathematik},
\textbf{533} (2001), 25--53.


\bibitem{reiten2001noetherianhereditarycategoriessatisfying}
I. Reiten and M. Van den Bergh,
Noetherian hereditary abelian categories satisfying Serre duality,
\emph{Journal of the American Mathematical Society}, \textbf{15} (2002), 295--366.

\bibitem{ringel1990hall}
C. M. Ringel,
Hall algebras and quantum groups,
\emph{Inventiones Mathematicae}, \textbf{101} (1990), 583--591.

\bibitem{rosso1989analogue}
M. Rosso,
An analogue of PBW theorem and the universal R-matrix for $U_h(\mathfrak{sl}_{N+1})$,
\emph{Communications in Mathematical Physics}, \textbf{124} (1989), 307--318.

\bibitem{sevenhant1999double}
B. Sevenhant and M. Van den Bergh,
On the double of the Hall algebra of a quiver,
\emph{Journal of Algebra}, \textbf{221} (1999), 135--160.

\bibitem{smith1998curves}
S. P. Smith and J. J. Zhang,
Curves on quasi-schemes,
\emph{Algebras and Representation Theory}, \textbf{1} (1998), 311--351.

\bibitem{xiao1997drinfeld}
J. Xiao,
Drinfeld double and Ringel--Green theory of Hall algebras,
\emph{Journal of Algebra}, \textbf{190} (1997), 100--144.

\end{thebibliography}


\end{document}